\PassOptionsToPackage{mathlines}{lineno}
\documentclass[11pt]{article}

\usepackage{amsmath,amssymb,amsthm,mathtools}
\usepackage{booktabs}
\usepackage{tikz}
\usepackage{mathrsfs}
\usepackage{bm}
\usepackage{xcolor}
\usepackage[margin=1in]{geometry}
\usepackage{enumitem}
\usepackage[hidelinks]{hyperref}
\usepackage[capitalize]{cleveref}
\usepackage{lineno}
\usepackage[all,cmtip]{xy}

\definecolor{ink}{HTML}{17242E}
\definecolor{accent}{HTML}{13546B}

\theoremstyle{definition}
\newtheorem{theorem}{Theorem}[section]
\newtheorem{main}{Theorem}

\newtheorem{proposition}[theorem]{Proposition}
\newtheorem{lemma}[theorem]{Lemma}

\newtheorem{remark}[theorem]{Remark}

\numberwithin{equation}{section}
\newcommand{\C}{\mathcal C}
\newcommand{\D}{\mathcal D}
\newcommand{\T}{\mathcal T}
\newcommand{\B}{\mathcal B}
\newcommand{\st}{\mathcal S}
\newcommand{\Z}{\mathbb Z}
\newcommand{\CC}{\mathbb C}
\newcommand{\one}{\mathbf 1}
\newcommand{\id}{\mathrm{id}}
\newcommand{\Aff}{W_{\mathrm{aff}}}
\newcommand{\pr}{\operatorname{pr}}
\newcommand{\Rep}{\operatorname{Rep}}
\newcommand{\End}{\operatorname{End}}
\newcommand{\Hom}{\operatorname{Hom}}
\newcommand{\Ext}{\operatorname{Ext}}
\newcommand{\ch}{\operatorname{ch}}
\newcommand{\ord}{\operatorname{ord}}
\newcommand{\tr}{\operatorname{tr}}
\newcommand{\rad}{\operatorname{rad}}
\newcommand{\soc}{\operatorname{soc}}
\newcommand{\FPdim}{\operatorname{FPdim}}
\newcommand{\Ver}{\mathcal V_\ell}
\newcommand{\OO}{\mathsf{2O}}
\newcommand{\Fun}{\operatorname{Fun}}

\newcommand{\paper}[2]{\href{#1}{\emph{#2}}}
\newcommand{\vertex}[3]{\put(#1,#2){\circle{17}}\put(#1,#2){\makebox(0,0){\small\sffamily #3}}}
\newcommand{\keep}[3]{\put(#1,#2){\color{accent}\circle*{18}}\put(#1,#2){\makebox(0,0){\color{white}\small\sffamily\bfseries #3}}}

\hypersetup{
  pdftitle={Subregular tensor categories of type G2},
  pdfauthor={J. Greenough},
  pdfkeywords={braided finite tensor categories,
    quantum groups at roots of unity, type G2,
    subregular nilpotent orbits, tilting modules,
    M\"uger center, stable Chevalley property,
    Frobenius-Perron dimensions, modularization,
    Witt classes}
}\title{Subregular tensor categories of type \(G_2\)}
\author{Justin Greenough}
\date{\today}
\begin{document}
\maketitle
\begin{abstract}
We prove Conjectures~6.1 and~6.2 of Ostrik and Utiralova~\cite{OU} on subregular tensor categories of type~$G_2$. We extend their identification of the M\"uger center with $\Rep(S_3)$ from level seven to every admissible level, including those divisible by three. As an application we calculate \(76\) pairwise distinct Witt classes not admitting a fusion representative.
\end{abstract}
\noindent\textbf{2020 Mathematics Subject Classification.}
Primary 18M15. Secondary 17B37, 18M20.

\smallskip

\noindent\textbf{Keywords.}
Braided finite tensor categories, quantum groups at roots
of unity, type \(G_2\), subregular nilpotent orbits,
tilting modules, M\"uger center, stable Chevalley property,
Frobenius--Perron dimensions, modularization, Witt classes.
\tableofcontents

\section{Introduction}\label{sec:intro}
Semisimplification of the tilting category of a quantum group at a root of unity retains those tiltings indexed by points in the interior of the fundamental alcove. The quotient attached to the subregular cell retains one further family of tiltings which, in its abelian envelope, become projective covers. We determine how these additional projectives affect the tensor products of simple objects, the M\"uger center, and the Frobenius--Perron dimension in type $G_2$.

Ostrik and Utiralova \cite[Theorem~1.1]{OU} described the blocks of
the subregular categories in several Lie types. In type~$G_2$, they
showed that every nonsemisimple block has extension graph
$\widetilde E_7$. At level seven they determined the M\"uger center and proved that the modularization is completely anisotropic. This gave a Witt class without a semisimple representative. Their Conjectures~6.1 and~6.2 ask how much of the tensor structure and the dimension calculation persists at other levels. They also report a verification of Conjecture~6.1 at level eleven.

Let \(\mathfrak g\) be the complex simple Lie algebra of type \(G_2\), and let \(G_2(a_1)\) denote its subregular nilpotent orbit. For a root of unity \(q\) with \(\ell=\ord(q^2)\), we consider the braided finite tensor category
\[
 \C=\C_\ell=\C(G_2,G_2(a_1),\ell,q)
\]
constructed in \cite[\S2.3]{OU}. Throughout this paper the level is assumed to satisfy
\begin{equation}\label{eq:levels}
 \ell\ge7\ \text{and}\ 3\nmid\ell,
 \qquad\text{or}\qquad
 \ell\ge12\ \text{and}\ 3\mid\ell.
\end{equation}
The two ranges give different affine actions on the weight lattice. Write \(\omega_1,\omega_2\) for the fundamental weights, with \(\omega_1\) short, and \(T(\lambda)\) for an indecomposable tilting module or its image in \(\C\). Our first three theorems follow the order of the three claims made in \cite[Conjecture 6.1]{OU}.

\subsection{Dimensions, tensor products and the center}

Set \(S_j=2\sin(j\pi/\ell)\) and \([j]_\ell=S_j/S_1\). Normalize short roots to have squared length two. For \(s\) in the real weight space let \(t(s)\) be the point of the complex torus defined by \(t(s)(\nu)=\exp(2\pi\mathrm i(s,\nu)/\ell)\). For a tilting module \(Y\), write
\[
 \ch(Y)=\sum_{\nu\in P}\dim(Y_\nu)e^\nu
 \in\Z[P]^W
\]
for its formal character, where \(P\) is the weight
lattice and \(Y_\nu\) is the weight space of weight \(\nu\).

\begin{main}\label{main:dim}
For every tilting module \(Y\), the Frobenius--Perron dimension of its image in \(\C_\ell\) is \(\ch(Y)(t(s))\), where \(s=\omega_2/3\) if \(3\nmid\ell\) and \(s=\omega_1\) if \(3\mid\ell\). In particular,
\begin{equation}\label{eq:dim-main}
 \FPdim(\C_\ell)=
 \begin{cases}
  6\ell^4/(S_1^8 S_2^2),&3\nmid\ell,\\[2pt]
  2\ell^4/(9S_1^4 S_2^2 S_3^4),&3\mid\ell .
 \end{cases}
\end{equation}
Writing \(d_i=\FPdim(T(\omega_i))\) and suppressing the subscript on \([j]_\ell\), one has
\[
 (d_1,d_2)=
 \begin{cases}
 (1+2[3],\ [5]+3[3]),&3\nmid\ell,\\
 ([3]+[5]-1,\ 2[7]-[5]+[3]+2+\mathbf1_{\{\ell=12\}}),&3\mid\ell .
 \end{cases}
\]
\end{main}

This proves Conjectures~6.1(1) and~6.2 of \cite{OU}. Conjecture 6.2 states both fundamental-dimension formulas for \(\ell\ge15\). At \(\ell=12\) the formula for \(d_1\) still holds, while the trivial Weyl factor in the projective cover of the unit contributes the additional \(1\) to \(d_2\) observed by Ostrik and Utiralova in \S6.1. 

For a finite tensor category \(\mathcal A\), denote by \(\underline{\mathcal A}\) the quotient by morphisms factoring through projectives and by \(\st(\mathcal A)\) its full additive subcategory of finite direct sums of images of simples. \(\mathcal A\) has the \emph{stable Chevalley property} if, for every pair of simple objects \(X,Y\in\mathcal A\), the tensor product \(X\otimes Y\) decomposes as \(S\oplus P\), where \(S\) is semisimple and \(P\) is projective. In this case \(\st(\mathcal A)\) is closed under tensor products. Let \(\Ver\) be the ribbon semisimplification of the tilting category at \(q\). For a finite group \(K\) with a central element \(z\) satisfying \(z^2=1\), write \(\Rep(K,z)\) for the category of finite-dimensional \(K\)-representations, with the
\((+1)\)- and \((-1)\)-eigenspaces of \(z\) as the even and odd parts,
respectively. The braiding sends \(v\otimes w\) to
\((-1)^{|v||w|}w\otimes v\) for homogeneous vectors \(v\) and \(w\). Write \(\OO\subset\mathrm{SL}_2(\CC)\) for the binary octahedral group.

\begin{main}\label{main:stable}
The category \(\C_\ell\) has the stable Chevalley property. There is a braided tensor equivalence
\[
           \st(\C_\ell)\simeq\Rep(\OO,-I)\boxtimes\Ver .
\]
\end{main}

The stable Chevalley property proves \cite[Conjecture~6.1(2)]{OU}. In the discussion following Question~6.9 of that paper, Ostrik and Utiralova predict contributions from tiltings, principal-block simples and Heller shifts to the full semisimplification. \cref{main:stable} identifies the first two factors in the stable subcategory generated by the simple objects. Thus the multiplicity of a nonprojective simple summand in a tensor
product of two simples is the product of the corresponding tensor
multiplicity for the binary octahedral group and the ordinary $G_2$
fusion coefficient given by Andersen and Stroppel
\cite[Eq.~(2.13)]{AS}. Of the eight simple objects in the binary octahedral factor $\Rep(\OO,-I)$, three are transparent in \(\C_\ell\).

\begin{main}\label{main:center}
There is a symmetric tensor equivalence
\[
\mathcal Z_2(\C_\ell)\simeq\Rep(S_3).
\]
Under this equivalence, the projective covers in \(\C_\ell\) of the three transparent simple objects are the tilting modules \(T(\lambda)\) with highest weights 
\[
\begin{array}{l|ccc}
\text{$\ell$ mod 3} & \text{trivial} & \text{standard} & \text{sign} \\
\midrule
\neq 0 & (\ell-5)\omega_1 & (\ell-3)\omega_2 & (2\ell-5)\omega_1 \\
0    & (m-3)\omega_2    & (\ell-5)\omega_1 & (2m-3)\omega_2 \\
\end{array}
\]\end{main}

The weights in the first line lie in the three alcoves specified in \cite[Conjecture 6.1(3)]{OU}. The second settles the question raised there about the possible loss of transparency when $3\mid\ell$.

\subsection{Modularization and Witt classes}

Let \(R=\Fun(S_3)\) with its left regular action in the M\"uger center, and put \(\D=\D_\ell=(\C_\ell)_R\), the category of right \(R\)-modules in $\C_\ell$. All such modules are local (dyslectic). The affine Weyl group at level \(\ell\) acts on shifted weights
\(\lambda+\rho\). Each orbit indexes a linkage summand of \(\C_\ell\), whose simple objects are the heads (the maximal semisimple quotients \(P/\operatorname{rad}P\)) of the projective covers \(T(\lambda)\) with \(\lambda+\rho\) in that orbit. Each such orbit contains a unique integral weight \(r\) in the closed fundamental alcove. We call the summand \emph{regular} if \(r\) lies in the interior of the alcove. For every other nonzero summand, \(r\) lies on an open wall. Write \(Q_8\subset\OO\) for the normal quaternion subgroup.

\begin{main}\label{main:mod}
The category \(\D_\ell\) is nondegenerate, has the stable Chevalley property and has no nontrivial invertible objects. One has
\[
 \FPdim(\D_\ell)=\tfrac16\FPdim(\C_\ell),\qquad
 \st(\D_\ell)\simeq\Rep(Q_8,-I)\boxtimes\Ver
\]
with a braided tensor equivalence. Each regular linkage summand gives one block of type \(\widetilde D_4\) in \(\D_\ell\). Each open wall summand with three simples gives one simple projective, and each with two gives three simple projectives.
\end{main}

For the last application we use the Witt group of nondegenerate braided finite tensor categories as in \cite[\S5]{OU}. \emph{Complete anisotropy} means that the tensor unit is the only indecomposable commutative exact algebra up to isomorphism.

\begin{main}\label{main:witt}
For \(\ell\in\{7,11,13,15,17,18,19\}\) the modularization \(\D_\ell\) is completely anisotropic. Choosing one \(q\) for each primitive value of \(q^2\) at these levels gives \(76\) pairwise distinct Witt classes, none of which has a fusion representative.
\end{main}

\subsection{Method of proof}

We use the abelian envelope theorem of Coulembier, Etingof and Ostrik~\cite{CEO} as applied in \cite[\S2.3]{OU}. In Section~\ref{sec:alcoves} we recall the structure of the subregular blocks and explain why the canonical functor from the tilting quotient to its abelian envelope induces an isomorphism on Hom spaces whenever the source or target maps to a projective object.
The proofs then proceed in three steps.

First, partial traces of monodromy distinguish the linkage summands. Testing transparency requires examining the unipotent part. In Sections~\ref{sec:translation} and~\ref{sec:center}, adjunction computes the images of simple heads under translation to an open wall. For each of the three candidate simples, tensoring with the seven-dimensional generator gives a simple object, and then the balancing relation determines the entire monodromy.

Second, let \(P(\one)\) be the projective cover of the unit. Its middle Loewy layer \(\operatorname{rad}P(\one)/\operatorname{soc}P(\one)\) is the simple object \(L_1\). Modulo projectives, tensoring with this object sends each simple in a regular block to the direct sum of its neighbors in the extension graph \(\widetilde E_7\).

Third, we differentiate the Weyl alternant on the reflection hyperplane of \cref{main:dim}. The resulting character vanishes on the killed tiltings by the rank-two parabolic relations. Its values on the surviving projective covers form a strictly positive eigenvector for tensor multiplication, which identifies the character with Frobenius--Perron dimension (\cref{sec:singular-evaluation}). These arguments hold at every admissible level. The Witt-class calculation in \cref{sec:witt} also uses the finite enumeration in \cref{app:arithmetic}.

In forthcoming work we apply the methods of this paper to the subregular tensor categories of remaining exceptional types \(F_4\), \(E_6\), \(E_7\), and \(E_8\), determine their M\"uger centers, and use the evaluation of tilting characters to prove the Frobenius--Perron dimension formula of \cite[Conjecture~6.3]{OU} for the subregular orbit in each of these types.

\section*{Acknowledgements}The author would like to thank Victor Ostrik for reviewing a previous version of this paper, and for sharing comments on some applications and further directions. 

\section[Alcoves and projective covers]{Alcoves and projective covers}\label{sec:alcoves}
\subsection{Shifted weights and affine reflections}

We identify the weight lattice \(P\) with \(\Z^2\) in the basis of fundamental weights and write \(u=(x,y)=\lambda+\rho\), where \(\rho=(1,1)\). Thus a dominant integral highest weight corresponds to a point with \(x,y>0\). For the chosen normalization, the Gram matrix and the generators of the finite Weyl group \(W\) are
\[
 G_P=\begin{pmatrix}2&3\\3&6\end{pmatrix},\qquad
 s_1(x,y)=(-x,x+y),\qquad s_2(x,y)=(x+3y,-y).
\]
Put \(g=\gcd(3,\ell)\) and \(m=\ell/g\). The shifted fundamental alcove \(A\) is the closed triangle cut out by \(x,y\ge0\) and \(h(x,y)\le\ell\). Its height function and affine reflection are given by
\[
\begin{array}{c|cc}
& h(x,y)& s_0(x,y)\\ \midrule
g=1&2x+3y&(\ell-x-3y,y)\\
g=3&3x+6y&(x,m-x-y).
\end{array}
\]
These are the two alcoves in \cite[\S2.2(7)]{OU}. Write \(A^\circ\) for the interior of \(A\), given by
\(x>0\), \(y>0\), and \(h(x,y)<\ell\). Then the condition \(\rho\in A^\circ\) is equivalent to that in \eqref{eq:levels}. For \(j\in\{0,1,2\}\), we call the wall of \(A\) fixed pointwise by \(s_j\) the \emph{\(j\)-wall}. The corresponding \emph{open \(j\)-wall} is obtained by removing its two endpoints.

Write \(\Aff=\langle s_0,s_1,s_2\rangle\) for the affine Weyl group acting on shifted coordinates. Put \((a,b)=(1,2)\) when \(g=1\) and \((a,b)=(2,1)\) when \(g=3\). The Coxeter orders of \(s_0s_a,s_as_b,s_0s_b\) are \(3,6,2\), respectively. Suppressing the letter \(s\) in a word and letting the rightmost reflection act first, the translation subgroup is
\begin{equation}\label{eq:lattice}
\Lambda_\ell=\ell\Z\omega_1+m\Z\omega_2,\qquad\Aff=\Lambda_\ell\rtimes W.
\end{equation}
Indeed, composing \(s_0\) with the parallel linear reflection gives translation by \(\ell\omega_1\) when \(g=1\) and by \(m\omega_2\) when \(g=3\). When \(g=1\), the short roots form the \(W\)-orbit of \(\omega_1\)
and span \(P\), so the translation lattice is \(\ell P\).
When \(g=3\), the long roots form the \(W\)-orbit of \(\omega_2\)
and span \(3\Z\omega_1+\Z\omega_2\), so the translation lattice is
\(m(3\Z\omega_1+\Z\omega_2)=\ell\Z\omega_1+m\Z\omega_2\).

\subsection{The subregular quotient}
In a ribbon category the braiding \(c\) and
the twist \(\theta\) satisfy a \emph{balancing equation}
\begin{equation}\label{eq:balancing}
 \theta_{X\otimes Y}
 =(\theta_X\otimes\theta_Y)c_{Y,X}c_{X,Y}
\end{equation}
for all objects \(X,Y\), together with the duality
identity \(\theta_{X^*}=(\theta_X)^*\)
\cite[Definition~8.10.1]{EGNO}. 
Let \(\T=\T(G_2,q)\) be the ribbon category of finite-dimensional type~\(1\) tilting modules for Lusztig's quantum group with divided powers, under the conventions assumed in \cite[\S2.2]{OU}. Denote by \(\Aff^0\) the minimal representatives for \(W\backslash\Aff\), so \(wA\) is dominant for \(w\in\Aff^0\). Let \(A_{\rm sr}\) be the subregular canonical right cell. It consists
of the elements of \(\Aff\) having a unique reduced expression whose
leftmost letter is \(s_0\) \cite[\S3.2]{OU}. The cell is labelled by
the subregular nilpotent orbit \(G_2(a_1)\), taken in the dual Lie
algebra when \(g=3\). In both cases \(a\) labels
the finite node adjacent to the affine node \(0\): this is node \(1\)
when \(g=1\) and node \(2\) when \(g=3\).

Call a dominant alcove \(wA\) \emph{allowed} if \(A_{\rm sr}\le_R\operatorname{cell}(w)\) in the right cell order. The thick tensor ideal \(\mathcal J\) is generated additively by the \(T(\lambda)\) for which \(\lambda+\rho\) belongs to at least one dominant alcove that is not allowed. Thus a label survives if and only if \emph{all} its incident alcoves are allowed. Let \(P_{A_{\rm sr}}\) consist of the remaining highest weights whose shifted labels belong to some \(wA\) with \(w\in A_{\rm sr}\). Define \(I_e\) to be the maximal tensor ideal of morphisms whose killed objects are those of \(\mathcal J\), where \(e\) is subregular. We use the functors
\[
 \T\longrightarrow\mathcal A=\T/I_e
       \xrightarrow{\ j\ }\C_\ell .
\]
The first is the additive quotient and the second is the functor to the abelian monoidal envelope. We say an object of \(\T\) \emph{survives} if its image is nonzero.

\begin{lemma}\label{lem:passage}
The functor \(j\) is faithful and monoidal. The objects
\(jT(\mu)\), for \(\mu\in P_{A_{\rm sr}}\), form a complete set of
pairwise nonisomorphic indecomposable projectives. The functor \(j\) is
full on morphism spaces whenever either endpoint is a direct sum of
projective lifts. Put
\(P^\sharp=\bigoplus_{\mu\in P_{A_{\rm sr}}}T(\mu)\) in \(\mathcal A\).
Then
\[
 \C_\ell\simeq\operatorname{mod}\!-\!\End_{\mathcal A}(P^\sharp),
 \qquad M\longmapsto\Hom_{\C_\ell}(jP^\sharp,M)
\]
is an exact equivalence of abelian categories.
\end{lemma}

\begin{proof}
By \cite[\S2.3]{OU}, the unique cover of the thick ideal \(\mathcal J\) is obtained by adjoining the finitely many indecomposables indexed by \(P_{A_{\rm sr}}\). Here we use \cite[Remark 2.5]{OU} for the extension of the cell-ideal description to every level for which the alcove contains an integral point in its interior. We apply the abstract criterion \cite[Theorem 2.4.1(2)]{CEO} as in \cite[Corollary 2.2 and Definition 2.3]{OU}, and note that the more restrictive assumptions of \cite[\S4.1.1]{CEO} on the quantum-group specialization are not needed.

The construction identifies the splitting ideal with the projectives of the envelope, and
\cite[Corollary 2.21 and Proposition 2.24]{BEO} give a braided functor and fullness as claimed. In particular,
\[
\End_{\C_\ell}(jP^\sharp)\simeq \End_{\mathcal A}(P^\sharp).
\]
The equivalence now follows by applying
\(\Hom_{\C_\ell}(jP^\sharp,-)\) to projective presentations.
\end{proof}

Rigidity makes tensor product in \(\C_\ell\) exact in each variable.
To extend the ribbon twist to an object \(M\) of \(\C_\ell\), choose
a projective presentation \(P_1\xrightarrow{d}P_0\xrightarrow{\pi}M\longrightarrow 0\). Choose lifts \(\widehat P_i\in\mathcal A=\mathcal T/I_e\) of the
projectives \(P_i\). By Lemma~\ref{lem:passage}, there is a morphism
\(\widehat d:\widehat P_1\to\widehat P_0\) in \(\mathcal A\) with
\(j(\widehat d)=d\). Naturality of the twist in \(\mathcal A\) then
gives \(d\,\theta_{P_1}=\theta_{P_0}d\) after applying \(j\).

The balancing identity follows by precomposing with epimorphisms from projectives in both variables. For the duality identity, a projective epimorphism \(P\twoheadrightarrow M\) gives a monomorphism \(M^*\hookrightarrow P^*\), and duals of projectives are projective. Thus naturality reduces the identity to that for \(P\). Fullness for maps from projectives to arbitrary tiltings ensures that the functor from \(\T\) preserves the original twist, and hence the ribbon traces.

There is a useful consequence for computations with simple objects. Write \(P_L\) for the projective cover of a simple \(L\), and \([M:L]\) for its composition multiplicity in \(M\). If \(D\) is an exact functor between direct summands of \(\C\) and \(U\) is its left adjoint, then \(U\) preserves projectives and
\begin{equation}\label{eq:cover-test}
[DL:Y]=\dim\Hom(P_Y,DL)=\dim\Hom(UP_Y,L)=[UP_Y:P_L]_{\mathrm{summand}} .
\end{equation}
The first equality uses exactness of \(\Hom(P_Y,-)\) and \(\End(Y)=\CC\), and the last expression counts direct summands, since an indecomposable projective admits a nonzero map to \(L\) precisely when it covers \(L\), and then the space of maps is one-dimensional. This identity allows us to recover the composition multiplicities of translated simple objects from the
decomposition of translated projective covers. 

\subsection{The subregular cell and the block labels}
By \cite[\S3.2]{OU}, \(A_{\rm sr}\) consists of the nonidentity elements with a unique reduced expression beginning with \(0\). The Coxeter orders above give the list
\begin{equation}\label{eq:words}
 (w_0,\ldots,w_7)=(0,\ 0a,\ 0ab,\ 0aba,\ 0aba0,\ 0abab,\ 0ababa,\ 0ababa0)
\end{equation}
(numbering agrees with \cite[Figures 4--6]{OU}). Let \(I_j\) consist of the indices whose word ends in \(j\). Then
\begin{equation}\label{eq:descents}
 I_0=\{0,4,7\},\qquad I_a=\{1,3,6\},\qquad I_b=\{2,5\}.
\end{equation}

For \(r\in A\cap P\), let \(\T_r\) denote the full additive subcategory of \(\T\) generated by the indecomposable tiltings \(T(\lambda)\) satisfying \(\lambda+\rho\in\Aff r\). By the linkage principle,
\[
\T=\bigoplus_{r\in A\cap P}\T_r.
\]
We call \(\T_\rho\), which contains the tensor unit, the \emph{principal linkage summand} of \(\T\). Let \(\B_r\) be the summand of \(\C\) whose projective covers have shifted highest weights in \(\Aff r\), and let \(\pr_r\) be its projection. Distinct orbits give orthogonal summands. Indeed Hom spaces between the corresponding tiltings vanish by linkage, and \cref{lem:passage} then gives a product decomposition of the endomorphism algebra of the projective generator. We call \(r\) \emph{regular} if \(r\in A^\circ\). For such \(r\) put
\[
 P_{i,r}=T(w_i r-\rho),\qquad L_{i,r}=\operatorname{head}P_{i,r}.
\]
For \(r=\rho\) write \(L_i=L_{i,\rho}\) for the simple object and \(P_i=P_{i,\rho}\) for its projective cover. In particular \(P_0\) covers \(L_0=\one\) by \cite[Lemma~3.10(1)]{OU}.

The block theorem \cite[Propositions 3.2, 3.13 and \S3.4]{OU} gives one block for each regular \(r\), with Cartan matrix \(C=2I+A_E\). Here \(A_E\) is the adjacency matrix of the following graph:
\begin{center}
\setlength{\unitlength}{1pt}
\begin{picture}(276,63)
\color{ink}\linethickness{.65pt}
\multiput(30,13)(39,0){6}{\line(1,0){21}}
\put(138,22){\line(0,1){21}}
\keep{21}{13}{0}\vertex{60}{13}{1}\vertex{99}{13}{2}\vertex{138}{13}{3}
\keep{138}{52}{4}\vertex{177}{13}{5}\vertex{216}{13}{6}\keep{255}{13}{7}
\end{picture}\\[1pt]
{\small The extension graph \(\widetilde E_7\). The filled vertices form \(I_0\).}
\end{center}
The head and socle of \(P_{i,r}\) are both \(L_{i,r}\), and \(\rad P_{i,r}/\soc P_{i,r}\) is the direct sum of the neighbors of \(i\), each with multiplicity one. Equivalently the basic algebra is the doubled tree algebra of \cite[\S3.1]{OU}. Paths of length two between distinct vertices vanish, the length-two returns at a fixed vertex agree after rescaling, and paths of length three vanish. Thus there are no self-extensions and each edge represents a one-dimensional extension space in each direction. In \cref{sec:translation} we check the effect of this labelling under translation.

\begin{lemma}\label{lem:facets}
If \(r\) belongs to the open \(j\)-wall, \(\B_r\) is semisimple with simple projectives \(S_{i,r}=T(w_i r-\rho)\) for \(i\in I_j\). A corner gives the zero summand. Every surviving indecomposable tilting is projective or is \(T(r-\rho)\) for regular \(r\).
\end{lemma}
\begin{proof}
Every nonidentity element of \(\Aff^0\) has a reduced word beginning with \(0\), so it is \(\le_R s_0\) by successive right multiplications along that word. The reverse inequality is required for its alcove to be allowed. It follows that the only allowed alcoves are indexed by the identity and \eqref{eq:words}. A shifted dominant integral weight is strictly inside the finite chamber, so all its incident alcoves are dominant.

At an open facet the two incident alcoves have labels \(w,ws_j\), with \(w\) the longer word. To survive, \(w\) must occur in \eqref{eq:words} and end in \(j\). Conversely every such word and its prefix are allowed, and their common open facet is in the open finite chamber. Distinct longer words yield distinct labels since the stabilizer of \(r\) is \(\langle s_j\rangle\). The corresponding tiltings are simple projectives by \cite[Corollary 3.8]{OU}. At a corner, the longest element of the incident parabolic coset has two right descents and is excluded from the list. The final claim follows from the description of \(P_{A_{\rm sr}}\).
\end{proof}

\subsection{Weyl characters and twists}

Let \(\chi_u\) be the Weyl character of highest weight \(u-\rho\), extended by \(W\)-antisymmetry and set equal to zero on finite reflection hyperplanes. We use \(\ch\) for the formal character defined in \S1.1. In particular, \(\ch P_i\) denotes the formal character of the tilting module \(T(w_i\rho-\rho)\) whose image in \(\C_\ell\) is the projective cover \(P_i\). Tilting characters form a unitriangular basis in the Weyl basis, and linkage projection selects the Weyl terms in the given orbit \cite[\S2.2]{OU}. For \(i\in I_j\) with \(i\ne7\) one has
\begin{equation}\label{eq:two}
\ch P_i=\chi_{w_i\rho}+\chi_{w_i s_j\rho}.
\end{equation}
With \(v=w_5\) and \(w_7=vs_as_0\), the exceptional formula is
\begin{equation}\label{eq:four}
 \ch P_7=\chi_{w_7\rho}+\chi_{w_7s_0\rho}+\chi_{vs_0\rho}+\chi_{v\rho}.
\end{equation}
In the character formulas of \cite[Proposition 3.3 and (3.2)]{OU}, the Weyl terms are indexed by pairs \(w,ws_j\), where \(s_j\) is the unique right descent of \(w_i\). Although \(vs_0\) lies outside the subregular cell, its contribution to \eqref{eq:four} is essential to the translation calculations in \cref{sec:translation}.

For a simple object \(L\), its \emph{twist scalar} is the scalar by which the ribbon twist \(\theta_L\) acts on \(L\). If the projective cover of \(L\) has shifted highest weight \(u=(x,y)\), then its simple head \(L\) has twist scalar
\begin{equation}\label{eq:twist}
\vartheta(u)=(q^2)^{d(u)},\qquad d(x,y)=\tfrac12\big((u,u)-(\rho,\rho)\big)=x^2+3xy+3y^2-7 .
\end{equation}
The exponent is constant modulo \(\ell\) on affine orbits by \eqref{eq:lattice}. On the indecomposable tilting with shifted highest weight \(u\), the twist differs from \(\vartheta(u)\id\) by a nilpotent endomorphism \cite[\S2.2(3)]{OU}. On any simple quotient of its image in \(\C\) this difference is a nilpotent scalar by naturality, and hence is zero.

\section[Translation]{Translation and simple heads}\label{sec:translation}

The character of a projective tilting determines how its translates decompose into indecomposable tiltings. To recover the effect of translation on a simple head, we translate the projectives in the target summand back to the source and use adjunction. At the affine wall the principal projective \(P_7\), whose character has four Weyl terms, must be treated separately.

\subsection{Translation on characters}
For \(r\in A\cap P\), let \(\eta_r\) be the dominant element of \(W(r-\rho)\), and set
\[
 K_r=T(\eta_r),\qquad J_r=\operatorname{Stab}_{\Aff}(r).
\]
Define functors between \(\B_\rho\) and \(\B_r\) by
\[
 D_r=\pr_r(K_r\otimes-)|_{\B_\rho},\qquad
 U_r=\pr_\rho(K_r\otimes-)|_{\B_r}
\]
and note that both are exact. The longest element of \(W\) acts by \(-1\), so \(K_r\) is self-dual, and hence \(D_r\) and \(U_r\) are adjoint in both orders and preserve projectives.

The same operations make sense on tiltings before taking the quotient. They preserve the tensor ideal, since projection onto a linkage summand is given by an idempotent. Moreover, linkage projection on tiltings agrees with projection in the envelope. Indeed a tilting has zero Hom from projective lifts in other orbits by the character pairing and linkage principle \cite[\S2.2(5)--(6)]{OU}. By \cref{lem:passage} the same vanishing holds in \(\C\), and Hom from the projective covers detects all composition factors. We use the same symbols for the resulting linear operators on the span of Weyl characters. The identities below are computed in the original tilting category.

\begin{lemma}\label{lem:translation}
For \(w\in\Aff\) one has
\begin{equation}\label{eq:translation}
D_r\chi_{w\rho}=\chi_{wr},\qquad U_r\chi_{wr}=\sum_{h\in J_r}\chi_{wh\rho}.
\end{equation}
If \(r\) is regular, \(D_r\) and \(U_r\) are inverse equivalences. In this case \(D_rP_i\simeq P_{i,r}\), \(D_rL_i\simeq L_{i,r}\), and \(T(r-\rho)\simeq L_{0,r}\).
\end{lemma}

\begin{proof}
The point \(r\) is the unique point of \(\Aff r\) nearest to \(\rho\). Indeed the orbit is discrete, and reflecting any point outside \(A\) in a violated bounding wall strictly decreases its distance to the interior point \(\rho\). The only point of the orbit in \(A\) is \(r\).

Every weight \(\nu\) of \(K_r\) satisfies \(\|\nu\|\leq\|\eta_r\|\), with equality only on the extremal orbit \(W\eta_r\), where the multiplicity is one. To see the strict inequality, replace \(\nu\) by its dominant conjugate \(\nu^+\). If \(\eta_r-\nu^+\ne0\), then
\[
\|\eta_r\|^2-\|\nu^+\|^2=\|\eta_r-\nu^+\|^2+2(\nu^+,\eta_r-\nu^+)>0
\]
by dominance. Writing \(n_\nu\) for the weight multiplicities of \(K_r\), the Weyl numerator formula gives
\begin{equation}\label{eq:weyl-shift}
\ch(K_r)\chi_u=\sum_\nu n_\nu\chi_{u+\nu}.
\end{equation}
At \(u=\rho\) the only possible shift into \(\Aff r\) is \(r-\rho\), which occurs with multiplicity one because it is extremal. Conversely, the shift \(h\rho-r\) with \(h\in\Aff\) has norm \(\|\rho-h^{-1}r\|\) and can occur only for \(h\in J_r\). Each such shift does occur, since it is the image of \(\rho-r\) under the linear part of \(h\), and \(-1\in W\), and they are distinct because \(\rho\) has trivial stabilizer.

For \(w\in\Aff\) with linear part \(\overline w\in W\), the identity \(wu+\nu=w(u+\overline w^{-1}\nu)\) and \(W\)-invariance of the weight multiplicities transport both calculations to the translates in \eqref{eq:translation}. If a finite reflection \(\sigma\) fixes \(wr\), the involution
\[
h\longmapsto (w^{-1}\sigma w)h
\]
of \(J_r\) pairs terms of opposite sign in the return sum. Thus the formula also respects the convention \(\chi_{wr}=0\) in this case.

Next, suppose \(r\) is regular. Equation~\eqref{eq:translation} shows that both composites preserve the characters of every tilting in their respective summands. By unitriangularity of indecomposable tilting characters they preserve isomorphism classes there. In particular \(D_rP_i\) is indecomposable before quotienting, since \(U_r\) kills no nonzero tilting in the target summand. Its highest weight is \(w_i r-\rho\). For the two-term characters this follows because the longer word crosses the common wall away from the fundamental alcove, adding a positive multiple of a positive root. For \eqref{eq:four} the same argument handles the prefixes \(w_7s_0\) and \(v\). The additional comparison follows from
\[
w_7r-vs_0r=(s_0r)_a\alpha_a,\qquad\alpha_1=(2,-1),\quad \alpha_2=(-3,2),
\]
by the reflection formulas of \cref{sec:alcoves}. Here \((s_0r)_a>0\) is the \(a\)-th fundamental-weight coordinate and we conclude \(D_rP_i\simeq P_{i,r}\).

In the envelope the two composites still fix the isomorphism classes of the indecomposable projectives. Biadjunction makes each composite self-adjoint. For example, if \(L\) is simple in \(\B_\rho\), then
\[
 \dim\Hom(P_i,U_rD_rL)=\dim\Hom(U_rD_rP_i,L)=\dim\Hom(P_i,L).
\]
As \(i\) varies, these dimensions give all the composition multiplicities of \(U_rD_rL\) by \eqref{eq:cover-test}, its sole composition factor being \(L\) with multiplicity one. The same argument works on the other side.

For regular \(r\), the functor \(D_r\) translates from \(\B_\rho\) to \(\B_r\), and \(U_r\) translates back. Let \(L\) be a simple object of \(\B_\rho\). We have just shown that \(U_rD_rL\) is simple and isomorphic to \(L\). The adjunction map \(L\to U_rD_rL\) is nonzero: if it were zero, the triangle identity would force the identity map of \(D_rL\) to be zero, although \(D_rL\ne0\). Thus \(L\to U_rD_rL\) is an isomorphism. The same argument for the other adjunction shows that \(S\to D_rU_rS\) is an isomorphism for every simple \(S\) in \(\B_r\). Since \(D_r\) and \(U_r\) are exact, induction on length shows that these adjunction maps are isomorphisms for every object in the respective blocks. Thus \(D_r\) and \(U_r\) are inverse equivalences. In particular, \(D_r\) sends the head \(L_i\) of \(P_i\) to the head \(L_{i,r}\) of \(P_{i,r}\), and by definition, \(D_r\one=T(r-\rho)\).
\end{proof}

\subsection{Translation onto a wall}
Let \(E_j\) denote the diagonal projection onto the coordinates indexed by \(I_j\). We use columns for the images of the basis vectors. 

\begin{proposition}\label{prop:wall}
Let \(r\) be an integral point on the open \(j\)-wall. For \(i\in I_j\), let \(S_{i,r}=T(w_i r-\rho)\) be the simple projective of \(\B_r\) from \cref{lem:facets}. Then
\[
U_r S_{i,r}\simeq P_i,\qquad D_rP_i\simeq S_{i,r}^{\oplus2}
\]
and for all \(i\) 
\begin{equation}\label{eq:heads}
D_r L_i\simeq
\begin{cases}
S_{i,r},&i\in I_j,\\
0,&i\notin I_j .
\end{cases}
\end{equation}
The matrix of \(U_rD_r\) on the projective basis is \(E_j C\).
\end{proposition}

\begin{proof}
Now \(J_r=\{1,s_j\}\), so \(D_rU_r\) acts by twice the identity on Weyl characters in the wall orbit. On the principal orbit, \(U_rD_r\) sends \(\chi_{w\rho}\) to \(\chi_{w\rho}+\chi_{ws_j\rho}\). When \(i\in I_j\), the Weyl terms of \(\ch P_i\) occur in pairs exchanged by this right multiplication, including both pairs in \eqref{eq:four}. By unitriangularity we obtain the isomorphisms
\[
 D_rU_rS\simeq S^{\oplus2},\qquad U_rD_rP_i\simeq P_i^{\oplus2}\quad(i\in I_j)
\]
on tilting lifts and hence on their images in the envelope, for each wall simple \(S\).

Identify the summands before quotienting, and for clarity write \(\widehat P_i\) and \(\widehat S_{i,r}\) for the original tiltings of these highest weights. The first isomorphism holds for every tilting in the wall summand, so \(U_r\) kills no nonzero tilting there.

For \(i\in I_j\), the leading Weyl character of \(D_r\widehat P_i\) is \(\chi_{w_i r}\) with multiplicity two. For \(i\ne7\) this follows immediately from \eqref{eq:two}. For \(i=7\) we have \(j=0\) and \(s_0r=r\), so
\eqref{eq:four} gives
\[
\ch(D_r\widehat P_7) =2\chi_{w_7r}+2\chi_{vr},\qquad w_7r-vr=r_a\alpha_a .
\]
The second weight is strictly lower since \(r_a>0\) on the open affine wall. This is the boundary specialization of the comparison in \cref{lem:translation}. Triangularity and positivity of Weyl multiplicities now give
\[
 D_r\widehat P_i\simeq\widehat S_{i,r}^{\oplus2}\oplus N
\]
for a tilting \(N\) in the wall summand, and applying \(U_r\) gives
\[
\widehat P_i^{\oplus2}\simeq(U_r\widehat S_{i,r})^{\oplus2}\oplus U_rN .
\]
Since \(U_r\widehat S_{i,r}\ne0\), by the Krull--Schmidt theorem we can write
\[
 U_r\widehat S_{i,r}\simeq\widehat P_i,\qquad U_rN=0,
\]
and hence \(N=0\) and both isomorphisms descend to \(\C\). For \(k\in I_j\), formula~\eqref{eq:cover-test} gives the wall multiplicity of a translated head
\[
 [D_rL_i:S_{k,r}]
 =\dim\Hom(U_rS_{k,r},L_i)
 =\dim\Hom(P_k,L_i)
 =\delta_{ki}.
\]
Semisimplicity yields \eqref{eq:heads}. The same adjunction for a projective input gives
\[
 [D_rP_i:S_{k,r}]=\dim\Hom(P_k,P_i)=[P_i:L_k]=C_{ki}
 \qquad(k\in I_j)
\]
and applying \(U_r\) restores only the rows indexed by \(I_j\), thus the projective matrix is \(E_jC\).
\end{proof}

\begin{remark}
When \(r\) lies on the open affine wall, the identifications \(U_rS_{i,r}\simeq P_i\) in \cref{prop:wall} also follow by comparing endomorphism spaces. For simple objects \(S,S'\in\B_r\), biadjunction gives
\[
\dim\Hom(U_rS,U_rS') =\dim\Hom(S,D_rU_rS')=2\delta_{S,S'}.
\]
Since every indecomposable projective in \(\B_\rho\) has a two-dimensional endomorphism algebra, each \(U_rS\) is indecomposable, and distinct wall simples give nonisomorphic projectives. Moreover, the isomorphisms \(U_rD_rP_i\simeq P_i^{\oplus2}\) for \(i\in I_0\), together with semisimplicity of \(\B_r\), show that each of \(P_0,P_4,P_7\) occurs among these images. The two-term character formula \eqref{eq:two} identifies the images of \(S_{0,r}\) and \(S_{4,r}\) with \(P_0\) and \(P_4\), respectively. The remaining identification \(U_rS_{7,r}\simeq P_7\) follows by elimination, and hence \(D_rP_7\simeq S_{7,r}^{\oplus2}\).
\end{remark}

\section{The M\"uger center}\label{sec:center}
Write \(M_{X,Y}=c_{Y,X}c_{X,Y}\) for the monodromy on \(X\otimes Y\). Recall that \(X\) is called \emph{transparent} whenever \(M_{X,Y}=\id\) for every \(Y\).

Our strategy in what follows is to exploit the fact that partial traces of monodromy on simple objects can be computed explicitly in terms of Weyl characters. The resulting scalars distinguish the linkage summands and hence force every transparent simple to lie in the principal block. Since these scalars agree for all simple objects in each linkage summand, they cannot distinguish the eight simple objects of the principal block from one another. We therefore show that transparency can be tested against the single tensor generator \(T(\omega_1)\) and use the translation functors of the preceding section, together with the balancing equation, to determine which of these eight objects are transparent. Finally, the extension structure of the principal block allows us to deduce semisimplicity of the M\"uger center and identify it as a symmetric tensor category.

\subsection{Partial traces and linkage}
For \(u\in P\) define \(t_u\in\Hom(P,\CC^\times)\) by \(t_u(\nu)=q^{2(u,\nu)}\). Let \(h_Y(X)\in\End(X)\) be the natural-in-\(X\) partial ribbon trace of \(M_{X,Y}\) over \(Y\). Write \(\dim_q(Y)\) for the quantum dimension of \(Y\), the ribbon trace of \(\id_Y\). If \(X\) is transparent, then \(M_{X,Y}=\id_{X\otimes Y}\), so taking the partial ribbon trace over \(Y\) gives \(h_Y(X)=\dim_q(Y)\id_X\).

\begin{lemma}\label{lem:links}
Let \(L\) be the simple head of a projective tilting \(T(\lambda)\) in \(\C\). For every tilting \(Y\),
\[
h_Y(L)=\ch(Y)(t_{\lambda+\rho})\id_L .
\]
These scalars separate the linkage summands. In particular every transparent simple lies in \(\B_\rho\), and tensoring by a transparent object preserves each \(\B_r\).
\end{lemma}

\begin{proof}
On the original tilting \(T(\lambda)\) the quantum Harish--Chandra calculation gives the indicated scalar on the highest-weight line \cite[\S2, equation (3), Lemma 3 and the proof of Proposition 2]{S}. Indeed the Cartan projection of the monodromy element suffices to compute this coefficient. Terms with a raising operator on the right annihilate the highest vector, and a remaining lowering operator cannot contribute to its highest-weight coefficient. The contribution of the weight space \(Y_\nu\) is
\[
 \dim(Y_\nu)\,q^{2(\lambda,\nu)}q^{2(\rho,\nu)},
\]
where the second factor in \(q\) comes from the ribbon trace. Summing over \(\nu\) gives the character value. On the tilting module \(T(\lambda)\), set
\[
N=h_Y(T(\lambda))
  -\ch(Y)(t_{\lambda+\rho})\id_{T(\lambda)}.
\]
Since \(N\) vanishes on the highest-weight line, it is a nonunit in the finite-dimensional local ring \(\End_{\T}(T(\lambda))\) and hence is nilpotent. Its image in \(\C_\ell\) is therefore nilpotent as well. By naturality of \(h_Y\), this image induces the endomorphism \(h_Y(L)-\ch(Y)(t_{\lambda+\rho})\id_L\) on the simple head \(L\). Since this endomorphism is a nilpotent scalar it must be zero. Note that, in particular, no division by the dimension of a projective is required.

The tilting characters span \(\CC[P]^W\) by unitriangularity. Invariant Laurent polynomials separate \(W\)-orbits on the torus, since one can interpolate on two disjoint finite orbits and average over \(W\). For \(u=(x,y)\), the kernel of \(u\mapsto t_u\) is
\[
 \{u:G_Pu\equiv0\pmod\ell\}=\{(x,y):x\equiv 3y\equiv0\pmod\ell\} =\Lambda_\ell .
\]
Thus two sets of scalar values agree precisely when the shifted weights lie in the same affine orbit. This reasoning uses all original tilting characters. If a tilting is killed by the quotient, its partial trace is zero there, so the corresponding character already vanishes at every point under consideration. A transparent simple has the same trace scalars as the unit and therefore belongs to \(\B_\rho\).

Finally, if \(V\) is transparent, the hexagon identities give
\[
M_{V\otimes X,Y}=\id_V\otimes M_{X,Y},\qquad h_Y(V\otimes X)=\id_V\otimes h_Y(X).
\]
For simple \(X\), naturality passes the same scalars to every simple constituent of \(V\otimes X\). The separation just proved, followed by biexactness of \(\otimes\), proves the claim for all \(X\in\B_r\).
\end{proof}

\subsection{A tensor generator}
Put \(H=T(\omega_1)\) and \(\beta=\omega_1+\rho=(2,1)\). The only dominant weight strictly below \(\omega_1\) is zero, and their twist exponents \(6\) and \(0\) are distinct modulo \(\ell\), and \(H\) therefore has the seven-dimensional Weyl character with weights
\begin{equation}\label{eq:seven-weights}
 0,\qquad\pm(1,0),\qquad\pm(-1,1),\qquad\pm(2,-1).
\end{equation}
The character pairing gives \(\End_{\T}(H)=\CC\), so its twist is \(\vartheta(\beta)\id_H\).

\begin{lemma}\label{lem:generator}
An object \(X\) of \(\C\) is transparent if and only if \(M_{X,H}=\id\).
\end{lemma}

\begin{proof}
By the Weyl character formula, the Weyl factors of \(H^{\otimes2}\) have highest weights \(0,\omega_1,\omega_2,2\omega_1\), each once. The only higher weight that could absorb the \(\omega_2\) factor is \(2\omega_1\). Their twist exponents \(12\) and \(14\) are distinct modulo \(\ell\), so \(T(\omega_2)\) occurs as a direct summand. For \(a',b'\geq0\), the tilting
\[
 H^{\otimes a'}\otimes T(\omega_2)^{\otimes b'}
\]
contains \(T(a'\omega_1+b'\omega_2)\) as its unique summand of highest weight \(a'\omega_1+b'\omega_2\). Hence every projective in \(\C\) is a summand of a finite direct sum of powers of \(H\). The hexagons and naturality show that \(M_{X,H}=\id\) implies \(M_{X,P}=\id\) for all projectives \(P\). For an epimorphism \(P\twoheadrightarrow Y\), exactness of \(X\otimes-\) and naturality yield \(M_{X,Y}=\id\).
\end{proof}

\subsection{The seven shifts}
Since \(\rho=(1,1)\) and \(s_1\rho=(-1,2)\), adding \(\rho\) to each of the seven weights in
\eqref{eq:seven-weights} and rearranging gives
\[
 \rho,\ s_1\rho,\qquad (0,1),\ (0,2),\qquad (2,0),\ (3,0),\qquad\beta.
\]
The first two points belong to the principal orbit. The other five are distinct representatives in \(A\), and \(K_r=H\) for each of them. At \(\ell=12\) the point \((0,2)\) is a corner and contributes nothing by Lemma~\ref{lem:facets}. The point \(\beta\) is on the open affine wall at \(\ell=7,12\) and is regular otherwise. The points \((0,1),(2,0),(3,0)\), together with \((0,2)\) when \(\ell\ne12\), lie on open finite walls. Formula~\eqref{eq:weyl-shift} applied to the Weyl terms of each \(P_i\) shows that this list exhausts the possible linkage summands of \(H\otimes P_i\), hence also of its quotient \(H\otimes L_i\).

It remains to determine the principal projection
\[
 B_1=\pr_\rho(H\otimes-)|_{\B_\rho}.
\]
On Weyl characters it acts by \(\chi_{w\rho}\mapsto\chi_{w\rho}+\chi_{ws_1\rho}\). This is the action of \(U_uD_u\) for \(u=(0,1)\) by \eqref{eq:translation}. Unitriangularity gives \(B_1P_k\simeq U_uD_uP_k\) for every \(k\). Since \(B_1\) is self-adjoint, \cref{prop:wall} yields
\begin{equation}\label{eq:principal-proj}
 [B_1L_i:L_k]=\dim\Hom(P_k,B_1L_i)  =\dim\Hom(B_1P_k,L_i) =(E_1C)_{ik}.
\end{equation}
Thus the matrix on simple classes is \(CE_1\), the transpose of \(E_1C\). For \(i\in I_1\) this gives only the equality of classes \([B_1L_i]=[P_i]\). For \(i\notin I_1\) it gives \([B_1L_i]=0\), hence \(B_1L_i=0\) by finite length. Note that we have used only the images of projectives up to isomorphism.

\begin{proof}[Proof of \cref{main:center}]
By \cref{lem:links} every transparent simple is among the eight \(L_i\), each of twist one. Since \(\theta_H=\vartheta(\beta)\id_H\), balancing gives an equality of endomorphisms of the entire product
\[
 M_{H,L_i}=(\theta_H^{-1}\otimes\theta_{L_i}^{-1})\theta_{H\otimes L_i}=\vartheta(\beta)^{-1}\theta_{H\otimes L_i}.
\]
Consider first \(i\in I_1\cup I_2\). The following choices give a nonzero simple summand \(D_rL_i\) of \(H\otimes L_i\) by \cref{prop:wall}.
\[
\begin{array}{c|c|r}
 \text{condition}&r&d(r)-d(\beta)\\ \midrule
 i\in I_1,\ \ell\ne12 &(0,2)&-1\\
 i\in I_1,\ \ell=12 &(0,1)&-10\\
 i\in I_2 &(3,0)&-4
\end{array}
\]
By balancing, \(M_{H,L_i}\) acts on this summand by \((q^2)^{d(r)-d(\beta)}\). None of these scalars equals one in the indicated range. This excludes the five vertices with finite descent.

For \(i\in I_0\) the principal projection vanishes by \eqref{eq:principal-proj}, and the finite-wall
projections vanish by \eqref{eq:heads}. The corner at level twelve contributes zero. Since \(K_\beta=H\), the only remaining projection is \(D_\beta L_i\), and we obtain
\[
 H\otimes L_i\simeq D_\beta L_i\simeq
 \begin{cases}
 L_{i,\beta},&\beta\in A^\circ,\\
 S_{i,\beta},&\ell=7,12 .
 \end{cases}
\]
Here we used \cref{lem:translation} and \cref{prop:wall}. In either case the entire tensor product is simple so its twist is therefore the scalar \(\vartheta(\beta)\), with no nilpotent part. Balancing gives \(M_{H,L_i}=\id\), equivalently \(M_{L_i,H}=\id\), and \cref{lem:generator} gives transparency.

Transparency passes to subquotients by naturality of the monodromy and exactness of the tensor product so every transparent object therefore has composition factors among \(L_0,L_4,L_7\). Since the corresponding vertices of \(\widetilde E_7\) are pairwise nonadjacent and the graph has no loops,
\[
 \Ext^1_{\C}(L_i,L_j)=0\qquad (i,j\in I_0).
\]
Induction on length now shows that every transparent object is semisimple.

To identify the symmetry, observe that every projective has categorical dimension zero. Otherwise coevaluation and evaluation would exhibit the unit as a summand of a projective, contrary to the structure of \(P_0\). Additivity of pivotal dimension \cite[Proposition 4.7.5]{EGNO} therefore places the vector of dimensions of the \(L_i\) in \(\ker C\). Solving the equations \(2d_i+\sum_{k\sim i}d_k=0\) with \(d_0=1\) gives
\begin{equation}\label{eq:marks}
(\dim_q L_i)_{i=0}^7=(1,-2,3,-4,2,3,-2,1).
\end{equation}
On the center the twist is trivial, so these ribbon dimensions restrict to the symmetric dimensions \(1,2,1\). Deligne's theorem \cite[Corollary 0.8]{Del} identifies the symmetric fusion category with \(\Rep(G,z)\) for a finite group \(G\) and a central parity element \(z\). Positivity on every simple object forces \(z=1\). The group has order \(1+4+1=6\) and a two-dimensional irreducible representation, hence must be \(S_3\). The standard and sign representations correspond respectively to \(L_4,L_7\). Evaluating \(w_0,w_4,w_7\) at \(\rho\) and subtracting \(\rho\) gives the highest weights in Theorem~\ref{main:center}.
\end{proof}

\section{Stable tensor products}\label{sec:stable}

In this section we prove \cref{main:stable} by computing tensor multiplication by a single simple object in every regular block. The calculation of \(L_1\otimes L_1\) at level seven in \cite[\S4.1, p.~17]{OU} suggests looking at the middle layer of the projective cover of the unit. A partial trace allows us to carry out this argument for an arbitrary simple object of nonzero categorical dimension.

\subsection{Tensoring the middle layer}
For a nonprojective simple object \(M\) write \(P(M)\) for its projective cover and put
\[
\mathsf H(M)=\rad P(M)/\soc P(M).
\]
An indecomposable projective is injective and hence has simple socle \cite[Proposition~6.1.3 and Remark~6.1.5]{EGNO}.  Unless the projective is simple, its socle lies in its radical, so the quotient is defined.

\begin{lemma}\label{lem:middle}
Let \(\mathcal A\) be a nonsemisimple pivotal finite tensor category with pivotal structure \(j\) and \(\soc P(\one)\simeq\one\). Suppose that \(M\) is a nonprojective simple object and that
\[
d(M)= \operatorname{ev}_{M^*}(j_M\otimes\id_{M^*})\operatorname{coev}_M\ne0 .
\]
Then there is a projective \(Q\) in \(\mathcal A\) such that
\[
\mathsf H(\one)\otimes M\simeq\mathsf H(M)\oplus Q .
\]
\end{lemma}

\begin{proof}
Fix the head and socle maps \(\pi:P(\one)\twoheadrightarrow\one\) and \(\iota:\one\hookrightarrow P(\one)\). Put
\[
p=\pi\otimes\id_M,\qquad i=\iota\otimes\id_M.
\]
For \(\pi_M:P(M)\twoheadrightarrow M\) the projective cover, we have lifts \(u:P(\one)\otimes M\to P(M)\) and \(v:P(M)\to P(\one)\otimes M\) with \(\pi_M u=p\) and \(pv=\pi_M\). Since \(uv\) induces the identity on the head of \(P(M)\), it is invertible. Replacing \(v\) by \(v(uv)^{-1}\) gives \(uv=\id\), and writing \(Q=\ker u\) we obtain
\[
 P(\one)\otimes M\simeq P(M)\oplus Q,\qquad p=(\pi_M,0).
\]
Let \(e\) be the idempotent of the first summand. We take the partial trace over the last tensor factor, using the same coevaluation and evaluation as in \(d(M)\), cf.\ \cite[(4.8)]{EGNO}. We claim that \(ei\ne0\). Indeed, otherwise \(b=\tr_M(e)\) would satisfy
\[
 \pi b=\tr_M(pe)=d(M)\pi,\qquad b\iota=\tr_M(ei)=0.
\]
The first identity makes \(b\) invertible on the simple head of \(P(\one)\), hence invertible on \(P(\one)\). The second then contradicts \(\iota\ne0\).

With respect to the above decomposition, write $i=(i_1, i_2)^{\mathsf T}$ for $i_1:M\to P(M)$, $i_2:M\to Q$. Since \(ei=(i_1,0)^{\mathsf T}\ne0\), we have \(i_1\ne0\). As \(M\) is simple and \(P(M)\) has simple socle, \(i_1\) identifies \(M\) with \(\soc P(M)\). By injectivity of \(Q\), the morphism \(i_2\) extends along the monomorphism \(i_1\) to a morphism \(u:P(M)\to Q\) satisfying \(ui_1=i_2\). The automorphism \(\left(\begin{smallmatrix}1&0\\-u&1\end{smallmatrix}\right)\) of \(P(M)\oplus Q\) preserves \(p\) and sends \(i\) to \((i_1,0)^{\mathsf T}\). Exactness of tensoring by \(M\) now gives
\[
\mathsf H(\one)\otimes M
\simeq\ker p/\operatorname{im}i
\simeq\mathsf H(M)\oplus Q .\qedhere
\]
\end{proof}

\subsection{The stable Chevalley property}
Return to \(\C\) and put \(X=L_1\). The block description in \cref{sec:alcoves} gives \(\mathsf H(\one)=X\). In the ribbon category \(\C\), we have \(d(M)=\dim_q M\). We first check the dimension hypothesis of \cref{lem:middle}. For regular \(r\), \cref{lem:translation} identifies \(L_{0,r}\) with the bottom-alcove tilting \(T(r-\rho)\). Its quantum dimension is nonzero by the quantum Weyl dimension formula, since neither \(r\) nor \(\rho\) lies on an affine reflection hyperplane. Since every projective object has categorical dimension zero, additivity of pivotal dimension \cite[Proposition 4.7.5]{EGNO} gives
\[
 2\dim_q L_{i,r}+\sum_{k\sim i}\dim_q L_{k,r}=0\qquad (0\leq i\leq 7).
\]
Thus the dimension vector of \(\B_r\) belongs to the one-dimensional kernel of the Cartan matrix \(C=2I+A_E\). By \eqref{eq:marks}, normalizing by its first coordinate gives
\[
 (\dim_q L_{i,r})_{i=0}^7=\dim_q L_{0,r}\,(1,-2,3,-4,2,3,-2,1).
\]
Since every entry of this vector is nonzero and every nonprojective simple object belongs to a regular block, the dimension hypothesis of \cref{lem:middle} is satisfied for every nonprojective simple object of \(\C\), so we have an isomorphism (in \(\C\))
\begin{equation}\label{eq:adjacency}
 X\otimes L_{i,r}\simeq\left(\bigoplus_{k\sim i} L_{k,r}\right)\oplus Q_{i,r},\qquad Q_{i,r}\ \text{projective},
\end{equation}
where \(k\sim i\) denotes adjacency in \(\widetilde E_7\). Each path from \(0\) to \(i\) of length \(n\) exhibits \(L_{i,r}\) as a direct summand of \(X^{\otimes n}\otimes T(r-\rho)\), and connectedness provides such a path for every \(i\). It follows that the tensor product of any two nonprojective simple objects is a direct summand of an object of the form
\[
 X^{\otimes N}\otimes T(r-\rho)\otimes T(s-\rho),
\]
where we used the braiding to move the copies of \(X\) together. The product of the two tiltings is a sum of simples and projectives by Lemmas~\ref{lem:facets} and~\ref{lem:translation}. Repeated application of \eqref{eq:adjacency} preserves this property, since tensoring preserves projectives. The Krull--Schmidt theorem passes the property to direct summands. Noting that products with a projective simple are already projective proves the first claim of \cref{main:stable}.

\subsection{The two stable factors}
Recall that \(\st(\C)\) is the full additive subcategory of the stable quotient \(\underline{\C}\) consisting of finite direct sums of images of nonprojective simple objects of \(\C\). By \cite[Propositions 4.2.12 and 6.1.3]{EGNO}, projective objects are closed under tensoring with arbitrary objects and under duality. Hence the morphisms factoring through projectives form a tensor ideal stable under duality, and the braiding, duality and twist of \(\C\) descend to a ribbon structure on \(\underline{\C}\). Since the unit is nonprojective, its endomorphism ring in \(\underline{\C}\) remains \(\CC\). Passing to the quotient preserves Hom spaces between nonprojective simples, since any simple whose identity factors through a projective is itself projective. Thus \(\st(\C)\) is semisimple with these simple objects. By the preceding argument it is closed under tensor products, and it is closed under duality since duality permutes the nonprojective simples, hence is therefore a braided fusion category.

Let \(\mathcal P\) be the fusion subcategory of \(\st(\C)\) generated by \(X\). By \eqref{eq:adjacency} at \(r=\rho\), the simple summands of powers of \(X\) are precisely the eight principal simples. Moreover, taking \(i=1\) and \(r=\rho\) in \eqref{eq:adjacency} and passing to the stable category gives
\[
X^{\otimes 2}\simeq\one\oplus L_2\qquad\text{in }\st(\C).
\]
The unit summand in \(X^{\otimes2}\) gives a nonzero morphism
\(X^*\to X\), hence an isomorphism. The eight summands occurring in
the powers of \(X\) therefore exhaust the simples of \(\mathcal P\).
The twist on each is trivial, so balancing makes \(\mathcal P\) symmetric. Hence these eight objects exhaust the simples of \(\mathcal P\). Since the twist is trivial on \(\mathcal P\), the balancing equation~\eqref{eq:balancing} implies that \(c_{Y,X}c_{X,Y}=\id_{X\otimes Y}\) for all \(X,Y\in\mathcal P\), thus \(\mathcal P\) is symmetric. 

Again by \cite[Corollary 0.8]{Del} we have a symmetric equivalence \(\mathcal P\simeq\Rep(K,z)\) for a finite group \(K\) and a central element \(z\) with \(z^2=1\). Let \(d_i\) be the ordinary dimension of the irreducible object corresponding to \(L_i\). Equation~\eqref{eq:adjacency} gives \(A_E d=d_1d\). The absolute values of the entries in \eqref{eq:marks} form a positive eigenvector of \(A_E\) with eigenvalue two. The graph is connected and both vectors have value one at the unit, so Perron--Frobenius uniqueness gives \(d_1=2\) and identifies the two vectors. The representation \(X\) is faithful because its powers contain every irreducible. Its symmetric dimension is \(-2\) by \eqref{eq:marks} and triviality of the twist, so \(z\) acts on it by \(-I\). Its ordinary determinant occurs in \(X^{\otimes2}\), whose sole one-dimensional constituent is the unit. Thus \(K\subset\mathrm{SL}_2(\CC)\), and its McKay graph \(\widetilde E_7\) identifies it as the binary octahedral group \cite{McK}.

We next identify the stable image of the tilting category with \(\Ver\) as a braided tensor category. To see this directly, the composite \(\T\to\C\to\underline{\C}\) kills all indecomposable tiltings outside the open fundamental alcove by \cref{lem:facets}. The remaining ones map to pairwise distinct simples of nonzero dimension. The functor is thus full onto its image, by taking matrices of scalar maps between isomorphic summands. A morphism in its kernel is negligible because the functor preserves ribbon traces and is faithful on scalars. Conversely, the trace pairing on the image is nondegenerate, being a sum of matrix trace pairings weighted by nonzero dimensions. Fullness therefore puts every negligible morphism in the kernel, identifying the image with the usual tilting semisimplification as in \cite[Theorem 5]{S}.

Finally, each \(L_i\) is a summand of a power of \(X\) in the stable category. Formula~\eqref{eq:adjacency} shows that \(L_i\otimes T(r-\rho)\) is supported stably in \(\B_r\). Projection to this summand preserves projectives, and for regular \(r\) we have \(K_r=T(r-\rho)\). Hence \cref{lem:translation} gives
\begin{equation}\label{eq:mixed}
L_i\otimes T(r-\rho)\simeq D_r L_i\simeq L_{i,r}\qquad\text{in }\underline{\C}.
\end{equation}
The two sides have twist scalar \(\vartheta(r)\), which is also the twist of \(T(r-\rho)\). Since \(L_i\) has trivial twist, balancing proves that \(\mathcal P\) and \(\Ver\) centralize one another. The tensor product functor
\[
\mathcal P\boxtimes\Ver\longrightarrow\st(\C),\qquad U\boxtimes V\longmapsto U\otimes V
\]
is therefore braided, with tensor constraint given by interchanging the two middle factors by the braiding. Formula~\eqref{eq:mixed} shows that it sends the simple objects bijectively to the simple objects of the target. Since both categories are semisimple, this functor is a braided tensor equivalence. Substituting \(\mathcal P\simeq\Rep(\OO,-I)\) via previous paragraphs gives the explicit formula
\[
\st(\C_\ell)\simeq\Rep(\OO,-I)\boxtimes\Ver,
\]
which is the second statement of \cref{main:stable}.

\section[Modularization]{Modularization and the action of the center}\label{sec:deeq}

\cref{main:center} identifies the transparent simple objects, and \cref{main:stable} describes tensor products modulo projectives. To determine the abelian blocks after modularization we compute the action of the transparent simple objects on the projective covers themselves. 

\subsection{Equivariantization and simple objects}

Let \(G=S_3\), \(V=L_4\) and \(J=L_7\), so \(V\) and \(J\) correspond to the standard and sign representations. The regular function algebra
\[
 R=\Fun(G)\simeq\one\oplus J\oplus V^{\oplus2}
\]
is connected, separable and commutative, and its twist is trivial. Recall that an algebra \(A\) in a finite tensor category
\(\C\) is called \emph{exact} if \(P\otimes M\) is projective in \(\C_A\) for every projective object \(P\in\C\) and every right \(A\)-module \(M\). Since every separable algebra is exact \cite[Lemma~5.3]{SY}, the algebra \(R\) is exact. Transparency of \(R\) makes every module local. Thus \(\D=\C_R\) is a braided finite tensor category with the induced ribbon structure (\emph{loc.~cit.} Theorem~5.21(c)). Let
\[
 F:\C\longrightarrow\D,\qquad
 X\longmapsto (X\otimes R,\id_X\otimes m_R)
\]
be the free right \(R\)-module functor, where \(m_R\) denotes the multiplication of \(R\), and let \(I:\D\to\C\) be its forgetful right adjoint. Right translations of \(G\) on \(R\) induce an action on \(\D\) by braided tensor autoequivalences. By \cite[Propositions 4.19, 4.22 and Lemma 4.24]{DGNO}, as in \cite[\S4.2]{OU}, we get
\begin{equation}\label{eq:equiv}
\C\simeq\D^G,\qquad FI(Y)\simeq\bigoplus_{g\in G}gY .
\end{equation}
Under this equivalence \(F\) forgets equivariance and \(I\) is both induction and coinduction. These functors are exact and preserve projectives. The dimension formula \(\FPdim(\D)=\FPdim(\C)/6\) follows from \cite[Lemma 5.15]{SY}.

If \(Y\) is transparent in \(\D\), so is each \(gY\). Faithfulness of \(F\) and \eqref{eq:equiv} imply that \(I(Y)\) is transparent in \(\C\). By \cref{main:center} its image under \(F\) is a sum of units. Thus every transparent \(Y\) is a sum of units, and \(\D\) is nondegenerate by \cite[Theorem 1.1]{Shi}.

\begin{lemma}\label{lem:free-heads}
The functor \(F\) preserves semisimplicity, heads, and socles. Every simple of \(\D\) is a summand of \(F(L)\) for some simple \(L\) of \(\C\). If \(U\in\Rep(G)\) and \(L\) is simple in \(\C\), then \(U\otimes L\) is semisimple.
\end{lemma}

\begin{proof}
The socle of an object with equivariance is invariant under the equivariance maps. For a simple equivariant object this socle must therefore be the entire underlying object. Conversely, equivariant objects with semisimple underlying object are semisimple, by averaging splittings over \(G\). Applying these two statements to the socle yields \(F(\soc M)=\soc F(M)\). The statement on heads follows by duality. Here averaging divides by \(6\) in \(\CC\), regardless of the order of \(q^2\).

For a simple \(Y\) of \(\D\), choose a simple subobject \(L\subset I(Y)\). Adjunction gives a nonzero map \(F(L)\to Y\), which splits by semisimplicity. Finally \(F(U\otimes L)\) is a sum of copies of \(F(L)\), so the converse above applies.
\end{proof}

\subsection{The action on the extension graph}

Every object \(X\in\C\) admits a canonical decomposition 
\[
X\simeq\bigoplus_{r\in A\cap P}X_r,\qquad X_r=\pr_r(X)\in\B_r
\]
into what are sometimes called \emph{linkage} summands. By \cref{lem:links}, tensoring by a transparent object preserves each \(\B_r\). In particular, if \(M\) is a right \(R\)-module, then \(M_r\otimes R\) belongs to \(\B_r\), so the action map \(M\otimes R\to M\) restricts to a map \(M_r\otimes R\to M_r\) for each \(r\). Thus the linkage decomposition of the underlying object of \(M\) is also a decomposition into right \(R\)-modules.

\begin{proposition}\label{prop:action}
In each regular block, \(J\) interchanges \(0\) and \(7\), \(1\) and \(6\), and \(2\) and \(5\), fixing \(3\) and \(4\). Suppress the regular label \(r\). For either triple \((i,k,j)=(0,4,7),(1,3,6)\) we have
\[
V\otimes L_i\simeq L_k\simeq V\otimes L_j,\qquad V\otimes L_k\simeq L_i\oplus L_k\oplus L_j.
\]
On the remaining pair,
\[
V\otimes L_2\simeq V\otimes L_5\simeq L_2\oplus L_5 .
\]
The same formulas hold on replacing simples by their projective covers. The action on an open \(j\)-wall is the restriction to \(I_j\).
\end{proposition}

\begin{proof}
On the principal block, tensoring by \(J\) induces a graph automorphism carrying \(0\) to \(7\) which determines the permutation. Let \(N\) be the matrix of tensoring by \(V\) on simples, written in columns. \(N\) is symmetric via self-adjointness and the semisimplicity from \cref{lem:free-heads}. By \eqref{eq:cover-test} its transpose is the matrix on projectives. Computing composition factors in two ways gives \(NC=CN\), hence \(NA_E=A_E N\). Starting with \(Ne_0=e_4\) in the coordinate basis, commutation gives \(Ne_1=e_3\) and \(Ne_2=e_2+e_5\). The identities \(V\otimes J\simeq V\) and \(V^{\otimes2}\simeq\one\oplus J\oplus V\) give the remaining columns.

The braiding interchanges a representation of \(G\) with \(K_r\), and \cref{lem:links} allows it to pass through a linkage projection. Thus tensoring by this representation commutes with \(D_r\) and \(U_r\). \cref{lem:translation} transports the formulas to a regular block. On a wall, apply \(U_r\) and use the pairwise distinct images \(U_rS_{i,r}\simeq P_i\) from \cref{prop:wall}.
\end{proof}

\subsection[The blocks after modularization]{From \(\widetilde E_7\) to \(\widetilde D_4\)}

\begin{proposition}\label{prop:fold}
For \(r\in P\cap A^\circ\), there are five simple objects of \(\D\) up to isomorphism whose underlying objects lie in \(\B_r\). They can be labelled \(A_r,B_r,Z_{1,r},Z_{2,r},Z_{3,r}\) so that
\begin{equation}\label{eq:free}
\begin{aligned}
F(L_{0,r})\simeq F(L_{7,r})&\simeq A_r,& F(L_{4,r})&\simeq A_r^{\oplus2}\\
F(L_{1,r})\simeq F(L_{6,r})&\simeq B_r,& F(L_{3,r})&\simeq B_r^{\oplus2}\qquad
\end{aligned}
F(L_{2,r})\simeq F(L_{5,r})\simeq\bigoplus_{i=1}^3 Z_{i,r}.
\end{equation}
These simples form one block of type \(\widetilde D_4\) with central vertex \(B_r\). For an open wall of type \(0,a,b\), respectively, the corresponding row of \eqref{eq:free} describes the image of the wall simples, all of whose constituents are projective.
\end{proposition}

\begin{proof}
Notationally suppress \(r\). By adjunction and Proposition~\ref{prop:action},
\[
\Hom_{\D}(F(L_i),F(L_j))\simeq \Hom_\C(L_i,R\otimes L_j).
\]
For \(i=0,1,2\) the endomorphism dimensions are \(1,1,3\), respectively, and the mixed Hom spaces between these three images vanish. A semisimple object with endomorphism algebra of dimension three is a sum of three pairwise distinct simples. Now \(F(J)\simeq\one\), \(F(V)\simeq\one^{\oplus2}\), and the formulas for \(J,V\) give \eqref{eq:free}. \cref{lem:free-heads} shows that these exhaust the simple objects over this summand. The three \(Z_i\) form a single \(G\)-orbit, since a proper orbit sum would give a proper equivariant subobject of \(L_2\). In particular their Frobenius--Perron dimensions agree. The same Hom calculation restricted to \(I_j\) proves the wall assertion, including transitivity for the three summands on the \(b\)-wall.

Next, write \(Q_T\) for the projective cover of a simple \(T\) in \(\D\). Since \(F\) preserves projectives and heads, \eqref{eq:free} holds also on replacing each simple by its projective cover. For \(M\in\D\), write \([M]\) for its class in the Grothendieck
group \(K_0(\D)\). The coefficient of a simple class \([S]\) in \([M]\) is the composition multiplicity \([M:S]\).  Applying \(F\) to the Cartan relations at \(0,1,2\) gives 
\begin{equation}\label{eq:cartan relations}
 [Q_A]=2[A]+[B],\qquad[Q_B]=[A]+2[B]+\sum_i[Z_i],\qquad \sum_i[Q_{Z_i}]=3[B]+2\sum_i[Z_i]
\end{equation}
and we get \([Q_{Z_i}:B]=1\), by transitivity, for each \(i\). At \(r=\rho\), \(F(P_0)\) covers the unit and has unit socle by \cref{lem:free-heads}, and hence \(\D\) is unimodular. By \cite[Lemma~3.11(1)]{OU}, \(\soc Q_{Z_i}\simeq Z_i\) for every regular \(r\). Since \(Q_{Z_i}\) also contains \(B\), it has length greater than one and the head and socle contribute two copies of \(Z_i\). The third relation in \eqref{eq:cartan relations} now implies
\[
[Q_{Z_i}]=2[Z_i]+[B].
\]
Thus the Cartan matrix is \(2I+A(\widetilde D_4)\), where \(A(\widetilde D_4)\) is the adjacency matrix of the affine Dynkin diagram \(\widetilde D_4\) with central vertex \(B\) and leaves \(A,Z_1,Z_2,Z_3\). Connectedness of this diagram implies that the five simples belong to a single block. Since the diagram is a tree, Proposition~3.2 of \emph{loc.~cit.} determines the block up to equivalence of abelian categories.
\end{proof}

\subsection{Stable factorization and invertible objects}
\begin{proof}[Completion of the proof of \cref{main:mod}]
A product of two simples of \(\D\) is a summand of \(F(L\otimes L')\) for simples \(L,L'\) of \(\C\). Since \(F\) preserves semisimplicity by \cref{lem:free-heads} and also preserves projectives, \cref{main:stable} implies that \(\D\) has the stable Chevalley property. Next we show that passage to the stable category commutes with taking modules over \(R\). 

\begin{lemma}The image of \(R\) in the stable category, still denoted by \(R\), satisfies
\begin{equation}\label{eq:stablefree}
\st(\D)\simeq\st(\C)_R
\end{equation}
as braided tensor categories. 
\end{lemma}
\begin{proof}
For the direction \( \st(\D)\rightarrow \st(\C)_R\) send a module \((Y,a)\) to its underlying object \(I(Y)\) and action \(a\) in the stable quotient of \(\C\). For \(Y\) semisimple, \(FI(Y)\) is semisimple by \eqref{eq:equiv}, so \(I(Y)\) is semisimple by averaging. As \(I\) preserves projectives, this assignment descends to stable morphisms.

Let \(s:R\to R\otimes R\) be the \(R\)-bimodule section of multiplication given by \(s(\delta_g)=\delta_g\otimes\delta_g\) in the standard basis of \(\Fun(G)\). For right \(R\)-modules \((M,a_M)\) and \((N,a_N)\), put
\[
\lambda_N=a_N\circ c_{R,N}:R\otimes N\longrightarrow N.
\]
The composition 
\[
e_{M,N}=(a_M\otimes\lambda_N)\circ(\id_M\otimes(s\circ\eta_R)\otimes\id_N)\in\End_\C(M\otimes N),
\]
is idempotent:
\[
e_{M,N}^2=e_{M,N},\qquad M\otimes_R N\simeq\operatorname{im}(e_{M,N}).
\]
The induced functor \(\underline I:\st(\D)\to\st(\C)\) lifts to a functor
\[
\widetilde I:\st(\D)\longrightarrow\st(\C)_R, \qquad  \underline{(M,a_M)}  \longmapsto(\underline{I(M)},\underline{a_M}),
\]
where underlines denote passage to the respective stable categories. Since the stable quotient preserves splittings of idempotents, the splitting of \(e_{M,N}\) induces natural isomorphisms
\[
\widetilde I(\underline M)\otimes_R \widetilde I(\underline N)\simeq\operatorname{im}(\underline{e_{M,N}})\simeq \widetilde I(\underline{M\otimes_R N}).
\]
These isomorphisms are compatible with the associativity constraints and braidings, since both are induced by those of \(\C\). Together with \(\widetilde I(\underline R)=R\), they equip \(\widetilde I\) with the structure of a braided tensor functor. Both adjoints \(F,I\) preserve projectives, so the adjunction descends to stable Hom spaces. Indeed the adjoint of a map factoring through a projective factors through its image under the appropriate adjoint. For sums \(M,N\) of simples we obtain
\[
\underline{\Hom}_{\D}(F(M),F(N))\simeq \underline{\Hom}_{\C}(M,N\otimes R).
\]
The right-hand side computes morphisms between the corresponding free modules in \(\st(\C)_R\). Under the two free-module adjunctions, the comparison functor acts by this identification, since both adjunctions precompose a module map with the unit of \(R\). Thus \(\widetilde I\) is fully faithful on the full subcategory of \(\st(\D)\) consisting of objects \(\underline{F(M)}\) with \(M\) semisimple in \(\C\), and every object on the left of \eqref{eq:stablefree} is a retract of an object of that form by \cref{lem:free-heads}. We conclude the same on the right by separability. Both categories are idempotent complete and the lemma is proved.\end{proof}

Under \cref{main:stable} the three transparent simple objects belong to the principal factor and have positive symmetric dimensions, and therefore lie in its even subcategory \(\Rep(\OO/\{\pm I\})=\Rep(S_4)\). The resulting Tannakian subcategory corresponds to a quotient \(S_4\twoheadrightarrow S_3\) whose kernel is the normal Klein four subgroup and whose inverse image in \(\OO\) is \(Q_8\). Thus \(R\) is the function algebra of \(\OO/Q_8\). Taking the fiber at the identity coset identifies its equivariant modules with \(\Rep(Q_8,-I)\), with inverse given by induction. The central involution acts on the fiber with the original parity. Together with \eqref{eq:stablefree} this proves the claimed braided factorization.

It remains to exclude nontrivial invertibles. The object \(F(H)\) is simple by the first row of \eqref{eq:free} for regular \(\beta\), and by the same row on the affine wall for \(\ell=7,12\). Also \(H\) occurs as a subquotient of \(H^{\otimes2}\). Indeed its Weyl term splits off unless \(\ell\) divides \(14-6\) or \(12-6\), which leaves only \(\ell=8\) in which case \(s_0\beta=(3,1)\) and \(T(2\omega_1)=P_{0,\beta}\) in the square has head \(H\).

Put \(Y=F(H)\). If \(U\) is invertible, \(U\otimes Y\) is simple, so \(M_{U,Y}=c\,\id\) for some \(c\in\CC^\times\). The hexagons give \(M_{U,Y^{\otimes2}}=c^2\id\). By exactness of \(F\), the preceding subquotient of \(H^{\otimes2}\) exhibits \(Y\) as a subquotient of \(Y^{\otimes2}\). Naturality now gives \(c=c^2\) so we must have \(c=1\). For \(V\in\D\), a projective cover of \(I(V)\) is a summand of a finite sum of powers of \(H\) by the proof of \cref{lem:generator}. Applying \(F\) gives an epimorphism onto \(FI(V)\), of which \(V\) is a summand by \eqref{eq:equiv}. It follows that \(U\) centralizes every \(V\). Nondegeneracy gives \(U\simeq\one\).\end{proof}

\subsection{Ranks and small levels}
Let \(n\) count the regular integral points of \(A\) and \(n_j\) the integral points on the open \(j\)-wall. Counting simple isomorphism classes we obtain
\begin{equation}\label{eq:counts}
 \operatorname{rk}\C=8n+3(n_0+n_a)+2n_b,\qquad
 \operatorname{rk}\D=5n+n_0+n_a+3n_b .
\end{equation}
At level seven the data are \(n=1\), \((n_0,n_a,n_b)=(1,2,3)\). This recovers the ranks \(23,17\) and the respective counts \(15,12\) of simple projectives in \cite[Theorems 1.3 and 1.4]{OU}. The three projective covers in \cref{main:center} have highest weights \(2\omega_1,4\omega_2,9\omega_1\). At level twelve the data are \(n=1\), \((n_0,n_a,n_b)=(1,3,1)\), giving ranks \(22,12\).

At level thirteen the inequality \(2x+3y<13\) has eight positive integral solutions, and \((n_0,n_a,n_b)=(2,4,6)\). Thus \(\C\) has eight regular blocks and thirty simple projectives. The modularization has eight regular blocks and twenty-four simple projectives. The ranks are \(94\) and \(64\), respectively. The three covers have highest weights \(8\omega_1,10\omega_2,21\omega_1\). For example, the projection of \(H\otimes L_3\) to the wall at \((0,2)\) has twist \((q^2)^5\), whereas \(H\otimes L_4\) is simple of twist \((q^2)^6\).

\section[Dimensions]{Frobenius--Perron dimensions by singular characters}
\label{sec:singular-evaluation}

We are now ready to prove \cref{main:dim}. Recall that we write \(P=\Z\omega_1\oplus\Z\omega_2\) for the weight lattice of \(G_2\), and set
\[
 g=\gcd(3,\ell),\quad m=\ell/g,\quad t=2\pi/\ell,\quad S_j=2\sin(j\pi/\ell),\quad [j]=S_j/S_1.
\]
On the group algebra \(\CC[P]\) consider the evaluation
\begin{equation}\label{eq:dimcharacter}
\delta(e^\nu)=\exp\bigl(\mathrm i t(s,\nu)\bigr),\qquad s=\begin{cases}\omega_2/3,&g=1,\\ \omega_1,&g=3.\end{cases}
\end{equation}
Here \(e^\nu\) denotes the group algebra element corresponding to a weight \(\nu\). For \(u\in P\), write
\[
\mathscr A_u=\sum_{w\in W}\det(w)e^{wu}
\]
(the Weyl alternant) so that \(\mathscr A_\rho\chi_u=\mathscr A_u\). Both \(\mathscr A_u\) and  \(\mathscr A_\rho\) vanish at \(s\). Indeed, \(s_a\) fixes \(s\), so in each Weyl sum the terms indexed by \(w\) and \(s_a w\) have the same exponential factor and opposite signs. Differentiating the Weyl character identity in the direction of \(\alpha_a\) expresses \(\delta(\chi_u)\) in terms of affine-linear functions. First we see that these functions annihilate the relations imposed by the subregular quotient, and then positivity on projectives will identify the resulting character with Frobenius--Perron dimension.

\subsection{Relations in the principal linkage summand}
Let \(K_0(\T_\rho)\) be the abelian group generated by the isomorphism classes of tilting modules in \(\T_\rho\), and
\[
K=K_0(\T_\rho)\otimes_{\Z}\mathbb R.
\]
Let \(K_{\rm kill}\subset K\) be the real span of the classes of indecomposable tiltings in \(\T_\rho\) whose image under the canonical functor \(\T\to\T/I_e\) is zero. By the Krull--Schmidt theorem, the classes of indecomposable tiltings in \(\T_\rho\) form an \(\mathbb R\)-basis of \(K\). For each dominant weight \(\lambda\), the Weyl character expansion of \(\ch T(\lambda)\) has the form
\[
\ch T(\lambda)=\chi_{\lambda+\rho}+\sum_{\mu<\lambda}m_{\lambda\mu}\chi_{\mu+\rho},
\]
where the sum runs over dominant weights strictly below \(\lambda\). Since the leading coefficient is one, the tilting characters are linearly independent and hence the character map
\[
\ch:K\longrightarrow\mathbb R[P]^W
\]
is injective. Identifying \(K\) with its image, we obtain a second basis of \(K\) consisting of the Weyl characters
\[
e_w=\chi_{w\rho},\qquad w\in\Aff^0.
\]
Allowing arbitrary \(w\in\Aff\) gives the presentation with relations \(e_{vw}=\det(v)e_w\) for \(v\in W\). Indeed the dominant alcoves represent the cosets in \(W\backslash\Aff\). Right multiplication \(e_w z=e_{wz}\) therefore makes \(K\) a right \(\Aff\)-module and we can write, for \(w\in\Aff\),
\[
w(u)=\overline w(u)+\lambda_w,\qquad \overline w\in W,\quad \lambda_w\in\Lambda_\ell,
\]
and put \(\varepsilon(w)=\det(\overline w)\). In particular, the image of the origin under \(w^{-1}\) is \(w^{-1}(0)=-\overline w^{-1}(\lambda_w)\), so that in particular
\[
w(u)=\overline w\bigl(u-w^{-1}(0)\bigr).
\]
\begin{lemma}\label{lem:fp-vector}
For distinct \(j,k\in\{0,1,2\}\), let \(J=\langle s_j,s_k\rangle\) be the subgroup generated by the reflections in the \(j\)- and \(k\)-walls of the fundamental alcove, and put \(N_J=\sum_{h\in J}h\). Then
\[
K_{\rm kill}=\operatorname{span}_{\mathbb R}\{e_x N_J y:x,y\in\Aff,\ J=\langle s_j,s_k\rangle,\ j\ne k\}.
\]
For every \(r\in P\otimes_{\Z}\mathbb R\), the map \(\Psi_r(e_w)=\varepsilon(w)(r-w^{-1}(0))\) vanishes on \(K_{\rm kill}\). The point \(0\) is the origin of the shifted coordinate plane.
\end{lemma}

\begin{proof}
Each open wall contains an integral point \(u\). On the finite walls take \((0,1)\) and \((1,0)\). On the affine wall take \(y=1\) or \(2\) so that \(x=(\ell-3y)/2\) is a positive integer when \(g=1\), and take \((m-2,1)\) when \(g=3\). For \(u\) on the open \(j\)-wall, \eqref{eq:translation} identifies \(U_uD_u\) on \(K\) with right multiplication by \(1+s_j\). Since the killed tiltings form a thick tensor ideal, \(U_uD_u\) preserves \(K_{\rm kill}\), so \(x s_j=U_uD_u(x)-x\) belongs to \(K_{\rm kill}\) for every \(x\in K_{\rm kill}\) and every \(j\).

By \cref{lem:facets} the quotient \(K/K_{\rm kill}\) admits the nine basis elements \([\one],[P_0],\ldots,[P_7]\) which remain distinct indecomposables in the additive quotient. For each surviving indecomposable \(T\), the ideal \(I_e(T,T)\) is proper because it does not contain \(\id_T\). Hence \(I_e(T,T)\) lies in the Jacobson radical of the local ring \(\End_{\T}(T)\), and the quotient endomorphism ring is again local. Now suppose \(f:T\to T'\) and \(g:T'\to T\) represent inverse isomorphisms between two such objects in the quotient. Then \(gf\) and \(fg\) differ from the respective identities by elements of \(I_e(T,T)\) and \(I_e(T',T')\). Both composites are therefore invertible, so \(f\) is already an isomorphism in \(\T\). On this quotient the image of \(1+s_j\) is
\(\operatorname{span}\{[P_i]:i\in I_j\}\). Inclusion follows by factoring through the semisimple wall summand, and equality follows from \(U_uD_uP_i\simeq P_i^{\oplus2}\) for \(i\in I_j\), by \cref{prop:wall}. In particular this description also covers the action on \([\one]\).

The group \(J\) is finite, and \(N_J(1+s_j)=N_J(1+s_k)=2N_J\). Since \(j\ne k\), the unique reduced word for \(w_i\) cannot end
in both \(s_j\) and \(s_k\), so \(I_j\cap I_k=\varnothing\). The images of \(1+s_j\) and \(1+s_k\) are therefore spanned by disjoint subsets of the basis of \(K/K_{\rm kill}\) and have zero intersection. It follows that \(N_J\) acts by zero, proving one inclusion. For the reverse inclusion, pass to the quotient of \(K\) by the relations \(e_xN_Jy=0\) for all \(x,y\in\Aff\) and all \(J=\langle s_j,s_k\rangle\) with \(j\ne k\). In a reduced expression containing a braid of length \(\ord(s_js_k)\), replace that subword, the longest element of \(J\), by the negative sum of the other elements of \(J\). All resulting terms have smaller length. The word property for Coxeter groups \cite[Theorem~3.3.1(ii)]{BB} and induction on length reduce the spanning set to elements having a unique reduced expression. We may pass at every step to minimal representatives for the left action of \(W\), changing only the sign. The remaining representatives are the identity and the eight words in \eqref{eq:words}. These nine classes span the quotient by the relations \(e_xN_Jy=0\). Since this quotient surjects onto the nine-dimensional space \(K/K_{\rm kill}\), the surjection is an isomorphism. Thus the elements \(e_xN_Jy\) span \(K_{\rm kill}\).

Finally \(\Psi_r\) respects the finite sign relation, since \(W\) fixes \(0\). For a generator \(e_xN_Jy\), its value is, up to the sign
\(\varepsilon(xy)\), the alternating sum over \(h\in J\) of \(r-y^{-1}h^{-1}x^{-1}(0)\). Translate the origin to the intersection of the two
walls of \(J\). The constant term cancels, and the linear term vanishes because \(\sum_{h\in J}\varepsilon(h)\overline h^{-1}\) has image in the common \((-1)\)-eigenspace of two reflections with distinct axes. This eigenspace is zero and the proof is complete. 
\end{proof}

\subsection{The singular Weyl formula and descent}
For \(u=(x,y)\in P\) define three angles, denoted locally by \(A,B,C\), by
\[
 (A,B,C)=
 \begin{cases}
 t(x+2y,x+y,y),&g=1,\\
 t(2x+3y,x+3y,x),&g=3 .
 \end{cases}
\]
For \(z=(z_1,z_2)\) put
\[
 b_u(z)=
 \begin{cases}
 z_1\sin A-(z_1+3z_2)\sin B+(2z_1+3z_2)\sin C,&g=1,\\
 z_2\sin A-(z_1+z_2)\sin B+(z_1+2z_2)\sin C,&g=3 .
 \end{cases}
\]
\(D=b_\rho(\rho)\) is strictly positive:
\[
D=\begin{cases}
\sin(3t)-4\sin(2t)+5\sin t=S_1^4S_2/2,&g=1,\\
\sin(5t)-2\sin(4t)+3\sin t=S_1^2S_2S_3^2/2,&g=3 .
\end{cases}
\]

\begin{proposition}\label{prop:dimdescent}
For \(w\in\Aff\) and \(u\in P\),
\begin{equation}\label{eq:fp-eval}
\delta(\chi_u)=\frac{b_u(u)}D,\qquad\delta(\chi_{wu})=\frac{\varepsilon(w)}D\,b_u(u-w^{-1}(0)).
\end{equation}
The evaluation of tilting characters by \(\delta\) induces a ring homomorphism on the Grothendieck ring of \(\mathcal A = \T/I_e\).
\end{proposition}

\begin{proof}
Evaluate the Weyl numerator identity at \(s+\tau\alpha_a\) and differentiate at \(\tau=0\). Both alternants vanish at \(s\), since \(s_a s=s\). After dividing out the factor \(\mathrm i t(\alpha_a,\alpha_a)/2\), the derivative for \(u\) is obtained by setting \(z=u\) in the identity
\begin{equation}\label{eq:weyl and tilting char formula}
\sum_{v\in W}\det(v)(vz)_a e^{\mathrm i t(s,vu)}=4\mathrm i\, b_u(z).
\end{equation}
To see the identity for all \(z\), pair each term with its left translate by \(s_a\) and then with its negative under \(-I\). The representatives \(1,s_b,s_b s_a\) give the terms involving \(\sin A,\sin B,\sin C\), respectively, with the coefficients in the definition of \(b_u(z)\). The derivative of the denominator gives the same factor times \(D\), proving the first formula in \eqref{eq:fp-eval}. By \eqref{eq:lattice}, \((s,\Lambda_\ell)\subset\ell\Z\), and the lattice is \(W\)-stable. Reindexing the sum \eqref{eq:weyl and tilting char formula} therefore gives
\[
 b_{wu}(\overline w z)=\varepsilon(w)b_u(z).
\]
Since \(wu=\overline w(u-w^{-1}(0))\), this proves the second formula in \eqref{eq:fp-eval}. Let \(r\) be an integral point of the closed fundamental alcove. On its linkage summand we have, before taking the quotient,
\begin{equation}\label{eq:dimreturn}
b_r\circ\Psi_r\circ U_r=|J_r|D\,\delta .
\end{equation}
Indeed, applying the left side to \(\chi_{wr}\) and using
\eqref{eq:translation} gives
\[
\begin{aligned}
\sum_{h\in J_r}\varepsilon(wh)b_r(r-h^{-1}w^{-1}(0))
&=\varepsilon(w)\sum_{h\in J_r}\varepsilon(h) b_r\bigl(\overline h^{-1}(r-w^{-1}(0))\bigr)=|J_r|\varepsilon(w)b_r(r-w^{-1}(0)).
\end{aligned}
\]
Since \(h^{-1}r=r\), covariance for the affine element \(h^{-1}\) gives \(b_r(\overline h^{-1}z)=\varepsilon(h)b_r(z)\), and thus \eqref{eq:dimreturn} for every \(r\) including points on walls and at corners. If a tilting is killed, its translate under \(U_r\) belongs to \(K_{\rm kill}\). \cref{lem:fp-vector} and \eqref{eq:dimreturn} now give zero evaluation. By the local-ring argument in \cref{lem:fp-vector} the kernel of the map of Grothendieck rings is spanned by the killed indecomposables. Since character evaluation is multiplicative and vanishes on the kernel of the quotient map, the composition \(\delta\circ\ch\) induces a ring homomorphism on the Grothendieck ring \(K_0(\mathcal A)\).
\end{proof}

\subsection{Positivity and the fundamental dimensions}
Write
\[
 f_0=\sin A-\sin B+2\sin C,\qquad f_1=2\sin A+\sin B+\sin C,\qquad f_2=\sin A+\sin B 
\]
so in particular \(2f_1=f_0+3f_2\). For an integral point \(u\) of the closed alcove let \(p_i(u)\) denote the evaluation of the character of \(D_uP_i\), computed by replacing \(\chi_{w\rho}\) by \(\chi_{wu}\) in \eqref{eq:two} and \eqref{eq:four}.

\begin{proposition}\label{prop:dimpositive}
The vector of translated evaluations is
\begin{equation}\label{eq:fp-vector}
 p(u)=\frac mD(f_0,f_1,3f_2,2f_1,2f_0,3f_2,f_1,f_0)^{\mathsf T}
\end{equation}
where the superscript $\mathsf T$ means matrix transposition. Every indecomposable projective has strictly positive evaluation. For every tilting \(Y\) its image in \(\C_\ell\) has Frobenius--Perron dimension \(\delta(\ch Y)\).
\end{proposition}

\begin{proof}
The terms in each character occur in pairs \(w,ws_j\), so the coefficient of \(u\) in \eqref{eq:fp-eval} cancels. Any such pair contributes \(m b_u(c)/D\), where
\[
 c=\varepsilon(w)\big((ws_j)^{-1}(0)-w^{-1}(0)\big)/m .
\]
Using the reflections of \cref{sec:alcoves}, the vectors for \(i=0,1,2\) are
\[
(c_0,c_1,c_2)=
\begin{cases}
((1,0),(2,-1),(3,-2)),&g=1,\\
((0,1),(-3,2),(-6,3)),&g=3 .
\end{cases}
\]
The vectors at \(3,4,5,6\) are \(2c_1,2c_0,c_2,c_1\), respectively. The two pairs in \eqref{eq:four} give \(3c_0\) and \(-2c_0\). Applying \(b_u\) proves \eqref{eq:fp-vector}. For regular \(u\) these are the evaluations on the \(P_{i,u}\). By \cref{prop:wall}, on an open \(j\)-wall the value on \(S_{i,u}\) is \(p_i(u)/2\) for \(i\in I_j\). Throughout the closed alcove \(0\le C\le B\), \(A=B+C\) and \(A+B\le2\pi\), so \(C\le2\pi/3\). Now, both
\[
\begin{aligned}
f_0=2\sin(C/2)\bigl(\cos((A+B)/2)+2\cos(C/2)\bigr),\qquad f_2=2\sin((A+B)/2)\cos(C/2)
\end{aligned}
\]
are positive in the interior. On the open affine wall \(A+B=2\pi\) and \(0<C<2\pi/3\), so \(f_0>0\). On the open \(a\)-wall \(B=C\) and \(f_0=f_2>0\), giving \(f_1>0\), while on the open \(b\)-wall \(C=0\) and \(f_2>0\). These are precisely the entries needed for all projectives.

Finally, let \(Q_1,\ldots,Q_s\) be all the indecomposable projectives of \(\C\), with chosen tilting lifts \(\widehat Q_j\), and put
\[
\xi_j=\delta(\ch\widehat Q_j)>0.
\]
For a tilting \(Y\), write
\[
N_{kj}=[Y\otimes Q_j:Q_k]_{\mathrm{summand}}.
\]
The projective decomposition of \(Y\otimes Q_j\) lifts to \(\mathcal A\) by \cref{lem:passage}. Multiplicativity and descent in
\cref{prop:dimdescent} give
\[
\sum_k\xi_kN_{kj}=\delta(\ch Y)\xi_j .
\]
Thus \((\xi_j)_j\) is a strictly positive left eigenvector of \(N\). The Frobenius--Perron dimensions of the \(Q_j\) give another such eigenvector with eigenvalue \(\FPdim(Y)\). Each eigenvalue equals the spectral radius, as one sees by diagonal conjugation to a nonnegative matrix with constant column sums. Thus the two eigenvalues agree.
\end{proof}

For the three opposite pairs of short roots the absolute pairings with \(s\) are \(1,1,0\) for \(g=1\) and \(2,1,1\) for \(g=3\). The corresponding lists for the long roots are \(1,1,2\) and \(0,3,3\). The fundamental Weyl characters consist of the short roots and one zero weight, and of all the roots and two zero weights, respectively. The only dominant weights strictly below \(\omega_2\) are \(0,\omega_1\), with twist exponents \(0,6\) compared with \(12\) for \(\omega_2\). The only possible coincidence in our range is with \(0\) at \(\ell=12\). There, \(s_0\rho-\rho=\omega_2\), so \eqref{eq:two} for \(P_0\) adds one copy of the trivial character. Put \(c_j=\cos(jt)\). Evaluating the fundamental characters by \cref{prop:dimpositive} therefore gives
\[
d_1=
\begin{cases}
3+4c_1, & g=1,\\
1+4c_1+2c_2, & g=3,
\end{cases}
\qquad\text{and}\qquad
d_2=
\begin{cases}
4+8c_1+2c_2, & g=1,\\
4+4c_1+2c_2+4c_3+\mathbf{1}_{\{\ell=12\}}, & g=3.
\end{cases}
\]
Using \([2k+1]=1+2\sum_{j=1}^k\cos(jt)\), for \(3\nmid\ell\) we obtain
\begin{equation}\label{eq:fundamental-dimensions}
\FPdim(T(\omega_1))=2[3]_\ell+1,\qquad\FPdim(T(\omega_2))=[5]_\ell+3[3]_\ell,
\end{equation}
as predicted in \cite[Conjecture~6.1(1)]{OU}. For \(3\mid\ell\) and \(\ell\ge15\) we obtain
\[
\FPdim(T(\omega_1))=[3]_\ell+[5]_\ell-1,\qquad\FPdim(T(\omega_2))=2[7]_\ell-[5]_\ell+[3]_\ell+2,
\]
as predicted in \cite[Conjecture~6.2]{OU}. At \(\ell=12\) the first formula in the latter pair remains valid, whereas
\[
 \FPdim(T(\omega_2))=2[7]_{12}-[5]_{12}+[3]_{12}+3.
\]
The additional trivial Weyl factor accounts for the discrepancy of one observed in \S6.1 of that paper.

\subsection{Summation over linkage orbits}
\begin{proof}[Completion of the proof of Theorem~\ref{main:dim}]
For a regular label \(u\), let \(d'_i=\FPdim(L_{i,u})\). The Cartan matrix gives \((2I+A_E)d'=p(u)\). Since \(2f_1=f_0+3f_2\), another solution is
\[
 v=\frac{m}{2D}(f_0,0,3f_2,0,2f_0,3f_2,0,f_0)^{\mathsf T}.
\]
In particular, if \(k\) denotes the column in \eqref{eq:marks}, then
\begin{equation}\label{eq:individual}
d'=v+\bigl(b_u(u)/D-v_0\bigr)k ,
\end{equation}
since the kernel is spanned by \(k\), \(k_0=1\), and \(L_{0,u}=T(u-\rho)\). Symmetry of the Cartan matrix gives \(p(u)^{\mathsf T}(d'-v)=0\). By the definition of the Frobenius--Perron dimension of a finite tensor category \cite[Definition~6.1.7]{EGNO}, this block contributes
\[
\sum_i\FPdim(P_{i,u})\FPdim(L_{i,u})= p(u)^{\mathsf T}v=(m/D)^2 Q(u),\qquad Q(u)=3f_0^2+9f_2^2 .
\]
On each open wall the contribution is \(\sum_{i\in I_j}p_i(u)^2/4=(m/D)^2 Q(u)/2\), which follows by substituting \(f_2=0,\ f_0=f_2,\ f_0=0\) on the walls \(0,a,b\), respectively. At each corner \(Q=0\). Put \(X=\sin A,\ Y=\sin B,\ Z=\sin C\). Then
\[
Q=12(X^2+Y^2+Z^2+XY+XZ-YZ).
\]
The reflections \(s_a,s_b\) send \((X,Y,Z)\) to \((X,Z,Y)\) and \((Y,X,-Z)\), respectively, so \(Q\) is \(W\)-invariant, and periodic under \(\Lambda_\ell=\ell\Z\omega_1+m\Z\omega_2\). On \(P/\Lambda_\ell\) the regular and open-wall orbits have sizes \(12\) and \(6\), since their stabilizers identify with the affine stabilizers of representatives in the alcove. Their relative weights in the sum are therefore precisely the factors \(1\) and \(1/2\) found above.

The exponentials of \(\mathrm i A,\mathrm i B,\mathrm i C\) are characters of \(P/\Lambda_\ell\). In the dual coordinates modulo \((\ell,m)\) their labels are given by \((1,2),(1,1),(0,1)\) for \(g=1\) and \((2,1),(1,1),(1,0)\) for \(g=3\). Together with their negatives these are six distinct nonzero labels throughout our range. Character orthogonality gives mean \(1/2\) for each sine square and zero for each cross term. Consequently \(Q\) has mean \(18\) on this group of order \(\ell m\) and we conclude that
\[
\FPdim(\C_\ell)=\frac{m^2}{12D^2}\sum_{u\in P/\Lambda_\ell}Q(u)=\frac{3\ell^4}{2g^3D^2}.
\]
Suppose first that \(3\nmid\ell\). Substituting \(g=1\) and \(D=S_1^4S_2/2\) gives
\[
\FPdim(\C(G_2,G_2(a_1),\ell,q))=6\frac{\ell^4}{(2\sin(\pi/\ell))^8(2\sin(2\pi/\ell))^2},
\]
which is the dimension formula of \cite[Conjecture~6.1(1)]{OU}. If \(3\mid\ell\), substituting \(g=3\) and \(D=S_1^2S_2S_3^2/2\) gives
\[
\FPdim(\C(G_2,G_2(a_1),\ell,q))=\frac{2}{9}\frac{\ell^4}{(2\sin(\pi/\ell))^4(2\sin(2\pi/\ell))^2(2\sin(3\pi/\ell))^4},
\]
as predicted in \cite[Conjecture~6.2]{OU}. This establishes \eqref{eq:dim-main} and completes the proof of \cref{main:dim}.
\end{proof}

\section[Witt classes]{Complete anisotropy and Witt classes}\label{sec:witt}
We now use the dimension formulas derived in \cref{sec:singular-evaluation} to establish complete anisotropy of the modularizations \(\D_\ell\) at the levels specified in \cref{main:witt}. Nondegenerate braided finite tensor categories \(\mathcal X\) and \(\mathcal Y\) are Witt equivalent when \(\mathcal X\boxtimes\mathcal Y^{\mathrm{rev}}\) is braided equivalent to the Drinfeld center of a finite tensor category \cite[Proposition~5.17(2)]{OU}. We extend the dimension argument of \cite[\S4.3, proof of Theorem~1.4(4)]{OU} by imposing a restriction from the projective cover of the unit.

\subsection{An obstruction from the unit cover}

Fix an admissible level \(\ell\) and write \(\D=\D_\ell=(\C_\ell)_R\) for the modularization of \(\C_\ell\), where \(R=\Fun(S_3)\). Write \(A_\rho=\one\), \(B=B_\rho\) and \(Z_i=Z_{i,\rho}\) in \eqref{eq:free}. Thus \(B\) is the central vertex of \(\widetilde D_4\), and \(\one,Z_1,Z_2,Z_3\) are its four neighbors. Fix an indecomposable commutative exact algebra \(E\) in \(\D\). By \cite[Proposition~5.6(2)]{OU}, \(E\) is simple as a right module over itself, and by \cite[Lemma~5.8]{SY}, \(\dim\Hom_{\D}(\one,E)=1\).

\begin{lemma}\label{lem:bound}
Let \(a=[E:\one]\) and \(b=[E:B]\). Then \(1\le a\le1+b\). Moreover, in the Grothendieck group \(K_0(\D)\) we have
\[
[E]\ne 2[\one]+[B].
\]
\end{lemma}
\begin{proof}
For a short exact sequence \(0\to S\to M\to N\to0\) with \(S\) simple, one has
\[
\dim\Hom(\one,M)\ge\dim\Hom(\one,S)+\dim\Hom(\one,N)-\dim\Ext^1(\one,S).
\]
By \cref{prop:fold}, \(\dim\Ext^1(\one,S)\) is one when \(S=B\) and zero otherwise. Induction on a composition series gives \(1\ge a-b\), and the unit gives \(a\ge1\).

Suppose \([E]=2[\one]+[B]\). We claim that \(\dim\Hom(E,\one)\le1\). For any nonzero \(f:E\to\one\), associativity makes the left radical of \(f\circ m_E\) a proper right ideal, so simplicity of the right regular module forces it to vanish. The induced monomorphism \(E\to E^*\) is an isomorphism by equality of Frobenius--Perron dimensions. Thus whenever there is a nonzero
\(f\), we must have \(\dim\Hom(E,\one)=\dim\Hom(\one,E^*)=\dim\Hom(\one,E)=1\).

If \(B\) were a simple subobject of \(E\) in \(\D\), then \(E/B\simeq\one^{\oplus2}\), since \(\Ext^1_\D(\one,\one)=0\), which would imply \(\dim\Hom_\D(E,\one)\ge2\), contradicting \(\dim\Hom_\D(E,\one)\le1\). Since \(\dim\Hom_\D(\one,E)=1\), we conclude that \(\soc_\D E\simeq\one\). The injective hull of \(\one\) is \(Q_{\one}\), the projective cover with class \(2[\one]+[B]\). Essentiality of the socle gives an embedding \(E\hookrightarrow Q_{\one}\), which is an isomorphism by length.

Finally \(E\) cannot be projective in \(\D\). Indeed the free module functor sends projectives to projectives since restriction of scalars is exact and thus \(E\otimes E\) would be projective as a right \(E\)-module, in which case the section \(\eta_E\otimes\id_E\) of the multiplication would exhibit \(E\) as a direct summand of the projective right \(E\)-module \(E\otimes E\). The tensor unit of \(\D_E\) would then be projective implying \(\D_E\) fusion with a semisimple Drinfeld center in characteristic zero \cite[Theorem 2.15]{ENO}. The factorization of this center in \cite[Corollary 5.14(a)]{SY} would then force \(\D\) to be semisimple, contrary to \cref{prop:fold}.
\end{proof}

\subsection{Dimension restrictions}
By \cref{main:mod}, the tensor unit is the only invertible object of \(\D\) up to isomorphism. By \cite[Corollary~5.12]{OU}, it therefore suffices to prove that every indecomposable commutative exact algebra in \(\D\) whose simple constituents have twist one is isomorphic to the tensor unit as an algebra.

Assume henceforth that every composition factor of \(E\) has twist one. Retain \(D,g,p_i\) from \cref{sec:singular-evaluation} and set \(M=\FPdim(\D)\), \(x=\FPdim(B)\), \(y=\FPdim(Z_i)\). The projective covers in \cref{prop:fold} have dimensions \(p_0(\rho)=2+x\) and \(p_1(\rho)=1+2x+3y\) at \(\one\) and \(B\), since \(F\) preserves Frobenius--Perron dimensions. Therefore
\begin{equation}\label{eq:sieve}
 x=p_0(\rho)-2,\quad y=1+\frac{p_1(\rho)-2p_0(\rho)}3,\quad M=\frac{\ell^4}{4g^3D^2}.
\end{equation}
By \eqref{eq:twist} a shifted label \(u=(u_1,u_2)\) contributing to \(E\) must satisfy
\begin{equation}\label{eq:twist-one}
u_1^2+3u_1u_2+3u_2^2\equiv7\pmod\ell .
\end{equation}
Among the integral points of \(A\) other than corners, the sole solution at \(\ell=7,11,13,15\) is \(\rho\). At each of the remaining three levels of \cref{main:witt} one further point occurs, on an open wall. Its label and the common dimension \(w\) of the resulting simple objects in \(\D\) are
\[
\begin{array}{c|ccc}
\ell&17&18&19\\ \midrule
u&(0,5)&(5,0)&(8,0)\\
w&p_1(u)/2&p_1(u)/2&p_2(u)/6
\end{array}
\]
which follow by enumerating \(0\le u_1,u_2\le\ell\) with \(h(u)\le\ell\) and using \cref{prop:fold}. In the last column a wall simple of dimension \(p_2(u)/2\) splits into three summands of equal dimension. Write \(c=\sum_i [E:Z_i]\) and let \(d\) be the total multiplicity of the additional wall constituents, zero in their absence. Set \(z=\FPdim(E)=a+bx+cy+dw\), omitting the final term when there is no additional wall. Nondegeneracy of \(\D\) and \cite[Lemma 5.17]{SY} give
\begin{equation}\label{eq:local}
 z^2\le M,\qquad L=M/z^2=\FPdim(\D_E^{\rm loc}).
\end{equation}
Here \(\D_E^{\rm loc}\) denotes the finite tensor category of local right \(E\)-modules. All these dimensions lie in \(K_\ell=\mathbb Q(2\cos(2\pi/\ell))\), as is also clear from the formulas in \cref{app:arithmetic}. Write \(N\) for the norm from \(K_\ell\) to \(\mathbb Q\). Two necessary conditions are
\begin{equation}\label{eq:two-tests}
 N(z)^2\mid N(M),\qquad
 |\sigma(L)|\le L\quad\text{for every embedding }\sigma:K_\ell\hookrightarrow\mathbb R .
\end{equation}
Indeed, in any finite tensor category the dimension of the category equals the Frobenius--Perron dimension of \(\bigoplus_S S^*\otimes P(S)\), where \(S\) runs through the simple objects. It is thus the spectral radius of a nonnegative integral matrix. Applied to the local module category this proves that \(L\) is an algebraic integer dominating its conjugates in absolute value. Taking norms in \(z^2L=M\) gives
\[
N(M)=N(z)^2N(L).
\]
Since \(L\) is an algebraic integer, \(N(L)\in\Z\), and hence \(N(z)^2\mid N(M)\), as claimed in \eqref{eq:two-tests}.

\begin{lemma}\label{lem:sieve}
At the seven levels of \cref{main:witt}, consider nonnegative integral tuples with \(1\le a\le b+1\), \(b+c+d>0\) and \(z^2\le M\). The only tuples satisfying \eqref{eq:two-tests} for \(L=M/z^2\) are \((2,1,0)\) at \(\ell=15\) and \((2,1,0,0)\) at \(\ell=18\).
\end{lemma}
\begin{proof}
The enumeration, including the comparisons of real algebraic numbers, is given in \cref{app:arithmetic}.
\end{proof}

\subsection{Separation of Witt classes}
\begin{proof}[Proof of \cref{main:witt}]
Both remaining tuples of \cref{lem:sieve} have class \(2[\one]+[B]\), excluded by \cref{lem:bound}. If \(b=c=d=0\), the same lemma gives \(a=1\). This proves complete anisotropy.

By \cite[Proposition 5.18]{OU}, a Witt class has a unique completely anisotropic representative up to braided equivalence. If it has a fusion representative, passage to local modules over a maximal indecomposable commutative exact algebra gives a fusion anisotropic representative, as observed immediately before \cite[Corollary 5.19]{OU}. Our categories have nonsemisimple principal blocks so their classes can admit no fusion representatives.

The seven ranks in Table~\ref{tab:arithmetic} are distinct. At a fixed level we distinguish the parameters using twists. First, the twist on \(\D\) is unique. A monoidal natural automorphism of the identity acts by a scalar on the simple tensor generator \(F(H)\). Since \(F(H)\) is a subquotient of its square, the scalar equals its square and hence is one. Naturality and generation then force the automorphism to be the identity on every object. Any two twists differ by such an automorphism, so a \(\CC\)-linear braided equivalence preserves the given twist. For \(j\in\Z/\ell\Z\), let \(m_\ell(j)\) count simples with twist \((q^2)^j\). By \cref{prop:fold},
\[
m_\ell(j)=\sum_{\substack{u\in A\cap P\\ d(u)\equiv j\pmod\ell}}\nu(u),
\qquad
\nu(u)=\begin{cases}
5&u\in A^\circ,\\
1&u\text{ on the open }0\text{- or }a\text{-wall},\\
3&u\text{ on the open }b\text{-wall},\\
0&u\text{ a corner}.
\end{cases}
\]
Changing \(q^2\) to \((q^2)^k\) can give a braided equivalence only if \(m_\ell(kj)=m_\ell(j)\) for every \(j\). The following consequences of the above sum force \(k\equiv1\bmod \ell\).
\begin{itemize}[leftmargin=1.5em,itemsep=2pt,topsep=3pt]
\item At eleven and seventeen the only missing residues are \(4\) and \(10\), respectively. At thirteen and nineteen the unique residues of multiplicity \(10\) and \(15\) are \(6\) and \(12\), respectively.
\item At fifteen the multiplicity-one residues are \(2,14\). Interchanging them would force \(k=7\), yet \(7\cdot14\equiv8\) has multiplicity zero.
\item At eighteen the unique residue of multiplicity eight is \(14\). Fixing it gives \(k\equiv1\bmod9\), so the only possible unit modulo eighteen is \(1\).
\item At seven the multiplicity-one residues are \(3,5,6\). The corresponding simple dimensions lie in \((27,28),(8,9),(5,6)\), respectively, by the wall evaluations at \((0,1),(0,2),(2,1)\). Since these dimensions are independent of the chosen primitive root, each of the three residues is fixed.
\end{itemize}
The number of distinct classes obtained is therefore
\[
 \sum_{\ell\in\{7,11,13,15,17,18,19\}}\varphi(\ell)=76 .
\]
This count uses one square root for each primitive \(q^2\) and leaves open whether the two choices yield equivalent categories.
\end{proof}

\begin{remark}
At levels eight and twelve the same arithmetic restrictions leave several candidates, including \((1,0,1)\). At each of the levels eight and twelve, five multiplicity tuples pass
both arithmetic tests. For example, \((1,0,1)\) permits any one of
the three classes \([\one]+[Z_i]\). Whether a nontrivial
indecomposable commutative exact algebra exists at either level
remains open.
\end{remark}

\appendix
\section[Exact arithmetic]{Exact arithmetic for the Witt-class calculation}\label{app:arithmetic}

This appendix gives the finite calculation used in \cref{lem:sieve}. The input consists of the dimension and twist formulas, the bound of \cref{lem:bound}, and the necessary conditions \eqref{eq:local}--\eqref{eq:two-tests}. We count multiplicity tuples, combining constituents of equal dimension as in \cref{sec:witt}. Supplementary Python code reproducing Table~\ref{tab:arithmetic}
and the twist multiplicities used in the proof of Theorem~\ref{main:witt} is available on request.

\begin{table}[htbp]
\centering
\small
\begin{tabular}{@{}rrrrl@{}}
\toprule
\(\ell\)&\(\operatorname{rk}\D\)&Size bound&Norm divisibility&After conjugate comparison\\
\midrule
7&17&65&5&none\\
11&45&104&2&none\\
13&64&169&2&none\\
15&22&86&5&\((2,1,0)\)\\
17&112&3170&4&none\\
18&33&341&24&\((2,1,0,0)\)\\
19&141&5271&1&none\\
\bottomrule
\end{tabular}
\caption{Successive restrictions on nontrivial multiplicity tuples.}\label{tab:arithmetic}
\end{table}

\subsection{Enumeration in the real cyclotomic field}

Set \(T=2\cos(2\pi/\ell)\) and work in \(\mathbb Q[T]/(\mu_\ell)\), using \(T\) also for the indeterminate. Its monic minimal polynomial is determined by
\[
 X^{\varphi(\ell)/2}\mu_\ell(X+X^{-1})=\Phi_\ell(X),
\]
where \(\Phi_\ell\) is the cyclotomic polynomial. Divide the sines in \eqref{eq:fp-vector} and the denominator \(D\) by \(\sin t\), using
\[
 U_0=0,\qquad U_1=1,\qquad U_{j+1}=TU_j-U_{j-1},
 \qquad U_j=\sin(jt)/\sin t .
\]
Together with \(4D^2=(4-T^2)(D/\sin t)^2\), this expresses \(x,y,w,M\) in the power basis. These are the inputs for the following three steps:

\begin{enumerate}
\item Increase \(b\) from zero while \((1+bx)^2\le M\). For each \(1\le a\le b+1\), increase \(c\) from zero while \((a+bx+cy)^2\le M\). When the extra wall is present, increase \(d\) from zero while \(z^2\le M\). Omit \(b=c=d=0\). Positivity makes the bounds exhaustive.
\item Compute \(N(z)\) and \(N(M)\) as determinants of multiplication in the power basis. Retain the tuple if \(N(z)^2\mid N(M)\).
\item For each remaining tuple compute \(L=M/z^2\) by inversion modulo \(\mu_\ell\). The distinguished embedding sends \(T\) to the largest root of \(\mu_\ell\). Reject the tuple if the absolute value of \(L\) at any other root exceeds its value at the largest root.
\end{enumerate}

We isolated the real roots of \(\mu_\ell\) in rational intervals and used rational interval arithmetic to establish the strict inequalities needed for Table~\ref{tab:arithmetic}.
\subsection{Two examples}

\paragraph*{\(\ell=7\).}Let \(\alpha=[3]_7+[5]_7=T^2+2T\). Using \(T^3+T^2-2T-1=0\) in \eqref{eq:sieve} gives
\[
 x=2+3\alpha,\qquad y=\alpha,\qquad M=49(7+15[3]_7+12[5]_7),\qquad N(M)=7^7 .
\] 
The twist multiplicities in increasing residue order are \((5,3,3,1,3,1,1)\). The multiplicity five of the trivial twist and the dimensions
\(x=2+3\alpha\) and \(y=\alpha\) agree with \cite[Lemma~4.12(2),(3)]{OU}. The bound from the unit cover and the divisibility of \(N(M)\) by \(N(z)^2\) reduce the number of intermediate candidates in our calculation.

\paragraph*{\(\ell=13\).}One has
\[
\begin{alignedat}{2}
\mu_{13}(T) &= T^6+T^5-5T^4-4T^3+6T^2+3T-1,
&\qquad M &= \frac{13^4}{(2-T)^4(4-T^2)},\\
y &= 6T^5+17T^4+T^3-23T^2-8T+1,
&\qquad x &= 3y+8.
\end{alignedat}
\]
Of the \(169\) tuples satisfying the size bound, only \((1,1,1)\) and \((2,3,4)\) satisfy the norm condition. Under \(T\mapsto T^2-2\), the first value of \(L\) moves from \((19,20)\) to \((37,38)\) and the second from \((1,2)\) to \((3,4)\). Both violate \eqref{eq:two-tests}.

\section*{AI use disclosure}
The author used OpenAI's ChatGPT to explore examples, develop and check
proofs, and revise the exposition. The author takes responsibility for
the mathematical claims and the final text.

\pdfbookmark[1]{References}{references}


\begingroup
\begin{thebibliography}{DGNO}
\setlength{\itemsep}{6pt}
\bibitem[AS]{AS}
H.~H. Andersen and C. Stroppel,
\paper{https://doi.org/10.1007/s10468-014-9479-6}{Fusion rings for quantum groups},
Algebr. Represent. Theory \textbf{17} (2014), 1869--1888.
\bibitem[BB]{BB} A. Bj\"orner and F. Brenti, \emph{Combinatorics of Coxeter Groups}, Graduate Texts in Mathematics 231, Springer, 2005.
\bibitem[BEO]{BEO} D. Benson, P. Etingof and V. Ostrik, \paper{https://arxiv.org/abs/2003.10499}{New incompressible symmetric tensor categories in positive characteristic}, Duke Math. J. \textbf{172} (2023), 105--200.
\bibitem[CEO]{CEO} K. Coulembier, P. Etingof and V. Ostrik, \paper{https://arxiv.org/abs/2511.08859}{Tensor ideals of abelian type and quantum groups}, arXiv:2511.08859 (2025).
\bibitem[Del]{Del} P. Deligne, \paper{https://www.ias.edu/sites/default/files/math/deligne/Tensorielles.pdf}{Cat\'egories tensorielles}, Mosc. Math. J. \textbf{2} (2002), 227--248.
\bibitem[DGNO]{DGNO} V. Drinfeld, S. Gelaki, D. Nikshych and V. Ostrik, \paper{https://arxiv.org/abs/0906.0620}{On braided fusion categories I}, Selecta Math. (N.S.) \textbf{16} (2010), 1--119.
\bibitem[EGNO]{EGNO} P. Etingof, S. Gelaki, D. Nikshych and V. Ostrik, \emph{Tensor Categories}, Mathematical Surveys and Monographs 205, American Mathematical Society, 2015.
\bibitem[ENO]{ENO} P. Etingof, D. Nikshych and V. Ostrik, \paper{https://arxiv.org/abs/math/0203060}{On fusion categories}, Ann. of Math. (2) \textbf{162} (2005), 581--642.
\bibitem[McK]{McK} J. McKay, \emph{Graphs, singularities, and finite groups}, Proc. Sympos. Pure Math. \textbf{37} (1980), 183--186.
\bibitem[OU]{OU} V. Ostrik and A. Utiralova, \paper{https://arxiv.org/abs/2602.10519v2}{A non-semisimple Witt class}, arXiv:2602.10519v2 (2026).
\bibitem[S]{S} S. F. Sawin, \paper{https://arxiv.org/abs/math/0308281}{Quantum groups at roots of unity and modularity}, J. Knot Theory Ramifications \textbf{15} (2006), 1245--1277.
\bibitem[Shi]{Shi} K. Shimizu, \paper{https://arxiv.org/abs/1602.06534}{Non-degeneracy conditions for braided finite tensor categories}, Adv. Math. \textbf{355} (2019), 106778.
\bibitem[SY]{SY} K. Shimizu and H. Yadav, \paper{https://doi.org/10.1007/s00029-026-01187-1}{Commutative exact algebras and modular tensor categories}, Selecta Math. (N.S.) \textbf{32} (2026), Art.~78.
\end{thebibliography}
\endgroup
\end{document}